\documentclass[12pt]{article}

\usepackage[T1]{fontenc}
\usepackage[utf8]{inputenc}
\usepackage[english]{babel}

\usepackage{amsmath,amssymb,amsfonts,amsthm,mathtools}

\usepackage{graphicx}
\usepackage{subcaption}
\usepackage[table]{xcolor}
\usepackage{enumitem}

\usepackage[hidelinks]{hyperref}

\newtheorem{lemma}{Lemma}[section]

\newtheorem{theorem}{Theorem}
\newtheorem{proposition}{Proposition}

\newtheorem{construction}{Construction}

\theoremstyle{definition}

\theoremstyle{remark}

\renewcommand{\arraystretch}{0.9}

\begin{document}

\title{Symplectic graphs over finite rings with a unique nonzero proper ideal via affine designs}

\author{
Anwita Bhowmik\textsuperscript{1},
Bart De Bruyn\textsuperscript{2},
Sergey Goryainov\textsuperscript{3},\\
and Vladislav V.~Kabanov\textsuperscript{3,4}
}

\date{}

\maketitle

\begin{center}
\textsuperscript{1}
Postdoctoral Research Station of Mathematics,
School of Mathematical Sciences,
Hebei Normal University,
Shijiazhuang 050024, P.R.~China

\vspace{0.5em}

\textsuperscript{2} 
Ghent University, Department of Mathematics, Computer Science and Statistics, Krijgslaan 
299 -- S9, 9000 Gent, Belgium

\vspace{0.5em}

\textsuperscript{3}
School of Mathematical Sciences,
Hebei International Joint Research Center for Mathematics and
Interdisciplinary Science,
Hebei Key Laboratory of Computational Mathematics and Applications,
Hebei Workstation for Foreign Academicians,
Hebei Normal University,
Shijiazhuang 050024, P.R.~China

\vspace{0.5em}

\textsuperscript{4}
N.N.~Krasovskii Institute of Mathematics and Mechanics,
Ural Branch of the Russian Academy of Sciences,
Yekaterinburg, Box 82, 620077, Russia

\vspace{0.5em}

\texttt{bhowmikanwita@gmail.com},
\quad
\texttt{bart.debruyn@ugent.be},
\quad
\texttt{sergey.goryainov3@gmail.com},
\quad
\texttt{vvk@imm.uran.ru}
\end{center}

\begin{abstract}
We establish an explicit connection between symplectic divisible
design graphs over finite commutative local rings with a unique
nonzero proper ideal and divisible design graphs constructed from
affine designs. We also prove that the
coefficient rings under consideration belong to exactly two families. 
The corresponding symplectic graphs have identical divisible-design 
parameters but distinguished by the existence of an independent transversal 
of the canonical partition. 
\end{abstract}
\medskip


\medskip


\section{Introduction}

A simple graph $\Gamma$ is called a \emph{divisible design graph} if
it is $k$-regular on $v=mn$ vertices and its vertex set admits a
partition into $m$ classes of size $n$, called \emph{canonical
classes}, such that any two distinct vertices have exactly
$\lambda_1$ common neighbours when they belong to the same canonical
class and exactly $\lambda_2$ common neighbours when they belong to
different canonical classes. Complete and edgeless graphs are
excluded. The parameters of $\Gamma$ are denoted by
$(v,k,\lambda_1,\lambda_2,m,n)$.
If $m=1$, $n=1$, or $\lambda_1=\lambda_2$, then the
common-neighbour condition does not distinguish pairs of vertices in
the same canonical class from pairs in different canonical classes.
In this case, the graph satisfies the common-neighbour condition of a
strongly regular graph. A divisible design graph is called
\emph{proper} if
$m>1$, $n>1$, and $\lambda_1\neq\lambda_2$.

Regarding the vertices of a divisible design graph as points and
their neighbourhoods as blocks gives rise to a divisible design.
Divisible designs were studied by Bose~\cite{Bo} and by Bose and
Connor~\cite{BC}. 

Such divisible designs constitute a particularly structured class: their points and blocks are indexed by the same set, with incidence determined by the adjacency. This additional graph-theoretic structure enriches the theory beyond that of divisible designs, making available tools from spectral graph theory, group actions, and graph isomorphism, and revealing connections with strongly regular graphs, association schemes, and finite geometry.

Divisible design graphs were introduced and studied by Haemers, Kharaghani, and Meulenberg~\cite{HKM}, who presented several
constructions based on a variety of combinatorial structures.
Subsequent developments appeared in
\cite{CH, Sh, VK, PSh, Ts, VK2, GK1, BGHS, GK2, SG2, BBG, BG, BGMX, VK1, VK3, MR}, while
divisible design graphs arising as Cayley graphs were investigated in \cite{KSh,CSv,R}.

A family of \emph{symplectic divisible design graphs}, defined using
symplectic forms over finite rings, was introduced by the first and third 
authors in~\cite{BG}. Let $K$ be a finite commutative local ring with
identity and with a unique nonzero proper ideal $J$, and suppose that
$K/J\cong\mathbb{F}_q$.
For each integer $e\geq2$, the construction in~\cite{BG} produces a
divisible design graph $Y(2e,K)$ whose vertices are the free rank-one
submodules of $K^{2e}$ and whose adjacency relation is determined by
a nondegenerate alternating bilinear form over $K$. 

A family of \emph{affine divisible design graphs} derived from affine
designs was introduced by the fourth author in~\cite{VK1}. Starting
from a symmetric $2$-design, a collection of affine designs indexed by
its points, and a system of block bijections satisfying an appropriate
symmetry condition, this construction produces a divisible design
graph whose parameters are determined by those of the input designs.

The symplectic and affine-design constructions can produce divisible design
graphs with identical parameters. This naturally raises two
questions: how the two constructions are related, and whether graphs
with the same parameters obtained from them must be isomorphic.

Our main result establishes an explicit connection between the
two constructions. We show that every symplectic divisible design
graph $Y(2e,K)$ over a ring $K$ as above arises from the affine-design
construction.

We also classify the possible coefficient rings. We prove that they
belong to exactly two families:
$\mathbb{F}_q[\varepsilon]/(\varepsilon^2)$ and $\operatorname{GR}(p^2,f)$,
where $q=p^f$ with $p$ prime and $f \in \mathbb{N}^\ast$. 
These are, respectively, the equal-characteristic and
mixed-characteristic cases. For fixed $q$ and $e$, the corresponding
symplectic divisible design graphs have the same divisible-design
parameters.

To distinguish these graphs, we introduce a graph-theoretic invariant:
the existence of an \emph{independent transversal} of the canonical
partition, that is, a set containing exactly one vertex from each
canonical class whose vertices are pairwise nonadjacent. 
We prove that such a transversal exists for
$Y(2e,\mathbb{F}_q[\varepsilon]/(\varepsilon^2))$ but does not exist for $Y(2e,\operatorname{GR}(p^2,f))$.
It follows that these two graphs are non-isomorphic despite having
identical divisible-design parameters. 
We therefore examine the
small case $q=2$ and $e=2$ separately. We construct the two graphs
explicitly and verify computationally that they are non-isomorphic,
although they have the same divisible-design parameters and
isomorphic full automorphism groups.

The paper is organised as follows. In
Section~\ref{sec:prelim}, we recall the affine-design construction and
the construction of symplectic divisible design graphs over finite
rings. We also describe the Hjelmslev-geometric interpretation of the
symplectic graphs and analyse the canonical partition and neighbourhood
structure of $Y(2e,K)$. In Section \ref{sec:neighbourstruct} we analyse the adjacency relation of $Y(2e,K)$ in terms of the Hjelmslev structure. In Section~\ref{sec:coeffrings}, we
classify the finite commutative local rings with identity having a
unique nonzero proper ideal and prescribed residue field.
In Section~\ref{sec:noniso}, we
introduce independent transversals, establish the algebraic obstruction
in the Galois-ring case, and prove the non-isomorphism theorem.
Section~\ref{sec:identification} gives the
explicit identification of the symplectic graph $Y(2e,K)$ with a graph obtained from the
affine-design construction. In Section~\ref{sec:condrec} we establish
the conditional recognition theorem. 
Finally, Section~\ref{sec:examples} presents the explicit computation
for $q=2$ and $e=2$ and discusses the automorphism groups of the
resulting graphs.

\section{Preliminaries}
\label{sec:prelim}

\subsection{Affine combinatorial construction}

We recall the construction of divisible design graphs based on affine
designs from~\cite{VK1}.

By an affine design with parameters $(q,r)$, we mean a resolvable $2$-design with point set of size $q^2r$ and block size $qr$. Its blocks are partitioned into
$(q^2r-1)/(q-1)$ parallel classes, each consisting of $q\geq 2$ pairwise disjoint blocks
that partition the point set. Two blocks belonging to distinct parallel
classes intersect in exactly $r\geq 1$ points. Any two distinct points occur together in a constant number of blocks, namely $(qr-1)/(q-1)$. Definitions and basic properties of affine designs can be found in the monograph \cite{St}.

Let $\mathcal D_i = (\mathcal{P}_i,\mathcal{B}_i)$, where $i\in[m] = \{1,\ldots,m\}$, $m\geq 2$,
be affine designs with parameters $(q,r)$. The designs are not
required to be isomorphic. Put
$\kappa = (q^2r-1)/(q-1)$,
and index the parallel classes of $\mathcal D_i$ by integers from
$[\kappa]$. 
Denote the $j$th parallel class of $\mathcal D_i$ by
$\mathcal{B}_i^j$. For $x\in\mathcal{P}_i$, let $B_i^j(x)$ be the unique block
of $\mathcal{B}_i^j$ containing $x$.

Let $A = (A_{ij})$ be a symmetric $0$-$1$ incidence matrix of a symmetric $2$-design with parameters
$(m,\kappa,\lambda)$; thus $A = A^{\mathsf T}$, every row has weight $\kappa$, and two distinct rows have scalar product $\lambda$.

Let $L = (e(i,j))$ be obtained from $A$ as follows. For each
$i\in[m]$, replace the $\kappa$ entries equal to $1$ in the
$i$th row by the elements of $[\kappa]$, each used exactly once,
and leave the zero entries unchanged. Thus
$e(i,j)\neq  0$ if and only if $A_{ij}\neq  0$,
and, for every $i\in[m]$, the map
$j\mapsto e(i,j)$ is a bijection from the support of the $i$th row of $A$ onto
$[\kappa]$. The matrix $L$ is not required to be symmetric.

For every pair $(i,j)$ such that $e(i,j)\neq 0$, choose a bijection
$$\sigma_{i,j}\colon
\mathcal{B}_i^{e(i,j)}
\rightarrow
\mathcal{B}_j^{e(j,i)}.
$$ Assume that
$\sigma_{j,i} = \sigma_{i,j}^{-1}$ for $i\neq  j$,
and that $\sigma_{i,i}$ is the identity map on
$\mathcal{B}_i^{e(i,i)}$ whenever $e(i,i)\neq 0$.

\begin{construction}\label{Con1}
Let $\Gamma$ be the graph with vertex set
$$V(\Gamma) = \bigsqcup_{i = 1}^{m}\mathcal{P}_i,
$$ where distinct vertices $x\in\mathcal{P}_i$ and $y\in\mathcal{P}_j$ are adjacent
if and only if
$e(i,j)\neq 0$ and
$y\notin \sigma_{i,j}\bigl(B_i^{e(i,j)}(x)\bigr)$.
\end{construction}

The symmetry of $A$, together with
$\sigma_{j,i} = \sigma_{i,j}^{-1}$, ensures that the adjacency relation
is symmetric. Since adjacency is defined only for distinct vertices,
$\Gamma$ is loopless. Combined with the symmetry of the relation, $\Gamma$ is a simple graph.

\begin{theorem}[Kabanov~\cite{VK1}]
\label{thm:affine-constr}
If $\Gamma$ is obtained from Construction~\ref{Con1}, then
$\Gamma$ is a divisible design graph with parameters
$$\left(
q^2rm,\,
qr(q^2r-1),\,
qr(q^2r-qr-1),\,
\lambda r(q-1)^2,\,
m,\,
q^2r
\right).
$$
\end{theorem}

\subsection{Symplectic graphs over finite rings}
\label{sec:symplectic}

Bhowmik and Goryainov~\cite{BG} introduced constructions of divisible
design graphs based on symplectic graphs over finite rings. 

Let $q$ be a prime power, let $e\geq2$, and let $K$ be a finite
commutative ring with identity having a unique nonzero proper ideal
$J$, and suppose that $K/J\cong\mathbb{F}_q$. 
Choose a nonzero element $\rho\in J$. Since $J$ is the unique
nonzero proper ideal of $K$, we have $J = \langle\rho\rangle$.
Fix an isomorphism $K/J\cong\mathbb{F}_q$, and use it
throughout to identify $K/J$ with $\mathbb{F}_q$.

Since $J$ is the unique nonzero proper ideal of $K$, it is the
unique maximal ideal, and hence $K$ is local. Since $J^2$ is an
ideal contained in $J$, we have
$J^2 = 0$ or $J^2 = J$. 
The latter possibility is excluded by Nakayama's lemma: since $J$ is
a finitely generated module over the local ring $K$, the equality
$J^2 = J$ would imply $J = 0$, contradicting the assumption that $J$ is nonzero. Therefore $J^2 = 0$. 

Consequently, the multiplication action of $K$ on $J$ factors
through $K/J$. Indeed, if $a-a'\in J$ and $j\in J$, then
$(a-a')j\in J^2 = 0$. 
Thus $J$ is naturally a vector space over
$K/J\cong\mathbb{F}_q$.

Using the generator $\rho$ fixed above, define
$\tau\colon\mathbb{F}_q\rightarrow J$,
where
$\tau(c) = \widetilde c\,\rho$, and
 $\widetilde c\in K$ is any representative of $c\in K/J$.
This map is well defined because two representatives differ by an
element of $J$, and $J^2 = 0$. It is $\mathbb{F}_q$-linear and
surjective because $J = \langle\rho\rangle$.

To see that $\tau$ is injective, consider the annihilator
 $\operatorname{Ann}_K(\rho) = \{a\in K:a\rho = 0\}$.

Since $J^2 = 0$, we have
$J\subseteq\operatorname{Ann}_K(\rho)$. 
Moreover, $\operatorname{Ann}_K(\rho)\neq  K$, since $\rho\neq 0$.
As $J$ is the unique nonzero proper ideal of $K$, it follows that
$\operatorname{Ann}_K(\rho) = J$. 
Consequently, $\tau(c) = 0$ only when $c = 0$. Hence $\tau$ is an
$\mathbb{F}_q$-linear isomorphism. In particular,
$|J| = q$, and $\dim_{\mathbb{F}_q}J = 1$. 

Although $\tau$ depends on the chosen generator $\rho$, the graphs $X(2e,K)$ and $Y(2e,K)$ defined below do not depend on this choice.

Applying $\tau$ coordinatewise gives an isomorphism
$\tau^{2e}\colon\mathbb{F}_q^{2e}\rightarrow J^{2e}$. 

For $h\in J^{2e}$, let
$\widehat h = (\tau^{2e})^{-1}(h)\in\mathbb{F}_q^{2e}$ be its coefficient vector. Thus
$h = \tau^{2e}(\widehat h)$. 

Let $K^\times$ denote the group of units of $K$, and put
$$ V' = 
\left\{
(a_1,\ldots,a_{2e})\in K^{2e}:
a_j\in K^\times\text{ for at least one }j\in [2e]
\right\}.
$$ Since $K$ is local, the nonunits are precisely the elements of
$J$; thus $V'$ is the complement of $J^{2e}$ in $K^{2e}$.

For $a,b\in V'$, define
$ a\sim b$ if and only if
$a = \lambda b$ for some $\lambda\in K^\times$.

Let $V = V'/\mathord{\sim}$, and denote the equivalence class of
$a = (a_1,\ldots,a_{2e})$ by
$[a] = [a_1,\ldots,a_{2e}]$. 

Since $|K| = |J||K/J| = q^2$, we have
$|V'| = |K|^{2e}-|J|^{2e} = q^{4e}-q^{2e}$. 

The action of $K^\times$ on $V'$ by scalar multiplication is free.
Indeed, if $\lambda a = a$ for some $a\in V'$, then $a$ has a unit
coordinate, and hence $\lambda = 1$. Moreover,
$|K^\times| = |K|-|J| = q^2-q$. 
Therefore
$$|V| = \frac{q^{4e}-q^{2e}}{q^2-q} = q^{2e-1}\frac{q^{2e}-1}{q-1}.$$ 
Let $$M = \begin{pmatrix}
O_e&I_e\\
-I_e&O_e
\end{pmatrix},
$$ where $O_e$ and $I_e$ are the $e\times e$ zero and identity matrices with entries over $K$, respectively.
For $a,b\in K^{2e}$, define
$$\beta(a,b): = aMb^{\mathsf T}
 = \sum_{i = 1}^{e}\left(a_i b_{e+i}-a_{e+i}b_i\right).$$ 
The matrix $M$ is invertible over $K$ with inverse $-M$, 
so $\beta$ is a nondegenerate bilinear form on
$K^{2e}$. Moreover, $\beta$ is an alternating form as well.

For $a = (a_1,\ldots,a_{2e})\in K^{2e}$, write
$$\overline a = (a_1+J,\ldots,a_{2e}+J)\in\mathbb{F}_q^{2e}.$$ Reduction modulo $J$ induces a nondegenerate alternating bilinear form
$$\beta_0\colon
\mathbb{F}_q^{2e}\times\mathbb{F}_q^{2e}
\rightarrow\mathbb{F}_q
\qquad
\text{given by}
\qquad
\beta_0(\overline a,\overline b) = \beta(a,b)+J.$$  

This is well defined. Indeed, if $a' = a+h_1$ and $b' = b+h_2$, where
$h_1,h_2\in J^{2e}$, then
$$\beta(a',b') - \beta(a,b) = \beta(a,h_2)+\beta(h_1,b)+\beta(h_1,h_2)\in J.$$ 
The matrix of $\beta_0$ is the image of $M$ in
$\operatorname{Mat}_{2e}(\mathbb{F}_q)$, with all the entries of $M$ reduced modulo $J$. Since $M$ is invertible, $\beta_0$ is nondegenerate.

If $h\in J^{2e}$ and $u\in K^{2e}$, then
\begin{equation}\label{eq:beta-coeff}
\beta(h,u)
 = 
\tau\bigl(\beta_0(\widehat h,\overline{u})\bigr),
\qquad
\beta(u,h)
 = 
\tau\bigl(\beta_0(\overline{u},\widehat h)\bigr).
\end{equation}
Indeed, multiplication of an element of $J$ by an element of $K$ depends only on the residue of the latter modulo $J$. Put $h = h' \rho$. Then $\beta(h,u) = h M u^T = (h' M u^T) \rho$ and hence $\tau^{-1}(\beta(h,u)) = (h' M u^T) + J = (h' + J) \overline{M} \bar u^T = \widehat{h} \bar M \bar u^T = \beta_0(\widehat{h},\bar u)$.

Since $\tau$ is injective, it follows that
$\beta(h,u) = 0$ if and only if
$\beta_0(\widehat h,\overline{u}) = 0$.

\begin{construction}\label{Con2}
The graphs $X(2e,K)$ and $Y(2e,K)$ have common vertex set $V$.
Let $[a]$ and $[b]$ be distinct vertices in $V$.
\begin{enumerate}
    \item $[a]$ and $[b]$ are adjacent in $X(2e,K)$ if and only if $\beta(a,b)\in K\setminus\{0\}$.
    \item $[a]$ and $[b]$ are adjacent in $Y(2e,K)$ if and only if $\beta(a,b)\in J\setminus\{0\}$.
\end{enumerate}
\end{construction}

These conditions are independent of the choice of vector
representatives for the elements of $V$. Indeed, for $\lambda,\lambda'\in K^\times$,
$\beta(\lambda a,\lambda'b) = \lambda\lambda'\beta(a,b)$.
Multiplication by a unit preserves both $K\setminus\{0\}$ and
$J\setminus\{0\}$. Hence both adjacency conditions are independent
of the chosen representatives.

Since $\beta(b,a) = -\beta(a,b)$,
both adjacency relations are symmetric, so both graphs are undirected.
Moreover, both graphs are loopless, since adjacency is defined only for distinct
vertices. For instance, if $[a] = [b]$, then $a = \lambda b$ for some
$\lambda\in K^\times$, and hence
$\beta(a,b) = \lambda\beta(b,b) = 0$. 
 
The edges of $X(2e,K)$ not belonging to $Y(2e,K)$ are precisely
the pairs for which the symplectic form takes a value in
$K\setminus J$. Thus $Y(2e,K)$ is a spanning subgraph of $X(2e,K)$.

\begin{theorem}[Bhowmik and Goryainov~\cite{BG}]
\label{thm:BG-param}
If $Y(2e,K)$ is obtained from Construction~\ref{Con2}, then
$Y(2e,K)$ is a divisible design graph with parameters
$$\begin{aligned}
v & = q^{2e-1}\frac{q^{2e}-1}{q-1}, & k & = q^{4e-3}-q^{2e-2},\\
\lambda_1& = q^{4e-3}-q^{4e-4}-q^{2e-2}, & \lambda_2 & = q^{4e-4}-q^{4e-5}-q^{2e-2}+q^{2e-3},\\
m & = \frac{q^{2e}-1}{q-1},& n & = q^{2e-1}.
\end{aligned}
$$
\end{theorem}

Put $d = 2e-1$. In Construction~\ref{Con1}, we will take each
$\mathcal D_i$ to be the point--hyperplane affine design of
$\operatorname{AG}(d,q)$, so that
$r = q^{d-2} = q^{2e-3}$. 

We now indicate the design parameters that will be used to identify
$Y(2e,K)$ with an instance of Construction~\ref{Con1}.

We take $A$ to be the symmetric incidence matrix of the
point--hyperplane design of $\operatorname{PG}(d,q)$, where hyperplanes are indexed
by points via the symplectic polarity associated with $\beta_0$.
For each $i$, let $u_i\in W = \mathbb{F}_q^{2e}$ be the chosen
normalized representative of the projective point
$\langle u_i\rangle$. Let $\widetilde u_i\in K^{2e}$ be a chosen lift of $u_i$, so that $\widetilde u_i\bmod J = u_i$.
Since $\beta$ is defined by the same matrix as $\beta_0$, its
reduction modulo $J$ is $\beta_0$. Consequently,
$\beta(\widetilde u_i,\widetilde u_j)\bmod J  =  \beta_0(u_i,u_j)$.
Therefore,
$$A_{ij} = 1
\quad\Longleftrightarrow\quad
\beta_0(u_i,u_j) = 0
\quad\Longleftrightarrow\quad
\beta(\widetilde u_i,\widetilde u_j)\in J.
$$ 
This symmetric design has parameters
$$\left(\frac{q^{2e}-1}{q-1},
\frac{q^{2e-1}-1}{q-1},
\frac{q^{2e-2}-1}{q-1}\right).
$$ Substituting these design parameters and
$r = q^{2e-3}$ into Theorem~\ref{thm:affine-constr} yields exactly the
parameters in Theorem~\ref{thm:BG-param}.

By Theorem~2 of~\cite{VK1}, the adjacency matrix of $X(2e,K)$ is
obtained from that of $Y(2e,K)$, with respect to the canonical
partition, by replacing every zero off-diagonal block by an all-one
matrix of the same size. We shall therefore focus henceforth on the graph $Y(2e,K)$.

\subsection{The Hjelmslev-geometric interpretation}
\label{sec:hjelmslev}

The ring-theoretic assumptions above show that $K$ is a finite local
ring of length two: $0\subset J\subset K,\, J^2=0,\, K/J\cong\mathbb{F}_q$.
 In fact, $K$ is a finite chain ring.
The projective Hjelmslev geometry $\operatorname{PHG}(2e-1,K)$ originates in the work of Hjelmslev~\cite{Hjelm}.
The projective Hjelmslev geometry may be described in terms of
free direct summands of $K^{2e}$; see \cite{HLCodes,HLArcs,Kl}.

Two points with distinct reductions determine a unique Hjelmslev
line. In a projective Hjelmslev plane, two lines with distinct
reductions meet in a unique point.

A vector $a\in K^{2e}$ generates a free rank-one submodule precisely
when it has at least one unit coordinate. Thus the point set of
$\operatorname{PHG}(2e-1,K)$ can be identified with
$V'/K^\times = V$. In particular, the common vertex set of
$X(2e,K)$ and $Y(2e,K)$ is the point set of a projective Hjelmslev
geometry.

Reduction modulo $J$ induces a natural map
$\pi\colon V\rightarrow\operatorname{PG}(2e-1,q)$,
where $[a]\mapsto\langle\overline{a}\rangle$.
The fibres of $\pi$ are the neighbour classes of the projective
Hjelmslev geometry. Two points of $V$ lie in the same neighbour class
if and only if their reductions determine the same point of
$\operatorname{PG}(2e-1,q)$. 
Note that $|\mathrm{PG}(2e-1,q)| = (q^{2e}-1)/(q-1)$ and each neighbour class has size $q^{2e-1}$.
Thus the canonical partition of $V$ consists of
$m = (q^{2e}-1)/(q-1)$ neighbour classes, each of size
$n = q^{2e-1}$.

The alternating form $\beta$ is compatible with this Hjelmslev
reduction. More precisely,
$\beta(a,b)\in J$ iff
$\beta_0(\overline{a},\overline{b}) = 0$.
Hence the quotient geometry $\operatorname{PG}(2e-1,q)$ carries the
symplectic polarity induced by $\beta_0$. If the hyperplane indexed by
$\langle u\rangle$ is the polar hyperplane
$u^\perp = \{\langle w\rangle : \beta_0(u,w) = 0\}$, then the
corresponding point--hyperplane incidence matrix is given by
$A_{ij} = 1$ if and only if $\beta_0(u_i,u_j) = 0$, or equivalently,
$\beta(\widetilde{u}_i,\widetilde{u}_j)\in J$.

Consequently, $Y(2e,K)$ may be viewed as a symplectic graph on the
points of $\operatorname{PHG}(2e-1,K)$. 
Its adjacency relation is a Hjelmslev refinement of symplectic orthogonality: distinct vertices 
$[a]$ and $[b]$ are adjacent if and only if  $\beta(a,b)\in J\setminus\{0\}$.
The condition $\beta(a,b)\in J$ is determined by the reductions and
means that the corresponding points of $\operatorname{PG}(2e-1,q)$ are symplectically orthogonal. The additional condition
$\beta(a,b)\neq 0$ records the nontrivial nilpotent, or infinitesimal,
part of the Hjelmslev structure.

This explains the divisible design parameters
$m = (q^{2e}-1)/(q-1)$ and $n = q^{2e-1}$. The parameter $m$ is the
number of points of the quotient projective geometry
$\operatorname{PG}(2e-1,q)$, while $n$ is the size of each Hjelmslev
neighbour class. Moreover, each neighbour class is naturally an affine
space of dimension $2e-1$ over $\mathbb{F}_q$, which is why the affine
designs of $\operatorname{AG}(2e-1,q)$ occur in the construction of
$Y(2e,K)$.

The edges present in $X(2e,K)$ but absent from $Y(2e,K)$ are
precisely the pairs for which
$\beta(a,b)\in K\setminus J$.
Equivalently, these are the pairs whose reductions are not orthogonal
with respect to $\beta_0$. Thus the quotient symplectic geometry
controls the off-neighbour-class blocks, whereas the nonzero elements
of $J$ control the finer Hjelmslev-level adjacency.

\subsection{The canonical partition of symplectic graphs}

As established in the preceding subsection, the vertex set $V$ of
$Y(2e,K)$ is the point set of the projective Hjelmslev geometry
$\operatorname{PHG}(2e-1,K)$, and the canonical partition of $V$ consists of the neighbour classes of this geometry. These neighbour
classes are precisely the fibres of the reduction map
$\pi\colon V\to\operatorname{PG}(2e-1,q)$ defined by
$\pi([a]) = \langle\overline{a}\rangle$. We now describe the
explicit structure of these neighbour classes.

Put $T = J^{2e}$, and regard $T$ as a $2e$-dimensional vector space
over $\mathbb{F}_q$. For $r\in[2e]$, let
$x^{(r)} = (0,\ldots,0,\rho,0,\ldots,0)$, where $\rho$ occurs in the
$r$th coordinate. Since $\{\rho\}$ is an $\mathbb{F}_q$-basis of
$J$, the vectors $x^{(1)},\ldots,x^{(2e)}$ form an
$\mathbb{F}_q$-basis of $T = J^{2e}$. 
Let $z_1,z_2,\ldots,z_q \in K$ denote a fixed set of $q$ representatives for the cosets modulo $J$. 
For $\boldsymbol{i} = (i_1,\ldots,i_{2e-t})\in[q]^{2e-t}$, put
$u_{t,\boldsymbol{i}} = (z_{i_1},\ldots,z_{i_{2e-t}},1,0,\ldots,0)$.

For $t\in[2e]$, put
$s_t = 2e-t+1$ and define
$H_t = \operatorname{span}_{\mathbb{F}_q}\{x^{(r)}:r\in[2e]\setminus\{s_t\}\} = \{h\in J^{2e}:h_{s_t} = 0\}$.
Thus $s_t$ is the position of the last nonzero coordinate of
$u_{t,\boldsymbol i}$.
Under the isomorphism $\tau^{2e}$, the corresponding hyperplane in
$\mathbb{F}_q^{2e}$ is
$\widehat{H}_t := (\tau^{2e})^{-1}(H_t) = \{\widehat{h}\in\mathbb{F}_q^{2e}:\widehat{h}_{s_t} = 0\}$.

When $t = 2e$, the set $[q]^0$ consists of the unique empty tuple
$\varnothing$, and $u_{2e,\varnothing} = (1,0,\ldots,0)$. Thus the
coordinate $s_t$ of $u_{t,\boldsymbol{i}}$ is $1$, and the
coordinates following it are zero.

The vectors $\overline{u}_{t,\boldsymbol{i}}$ are precisely the
normalized representatives of the points of $\operatorname{PG}(2e-1,q)$,
where normalization means that the last nonzero coordinate equals $1$.
Every point of $\operatorname{PG}(2e-1,q)$ has a unique normalized
representative of this form.

We claim that the neighbour class corresponding to the projective
point $\langle\overline{u}_{t,\boldsymbol{i}}\rangle$ is
$C(H_t,u_{t,\boldsymbol{i}})
= \{[u_{t,\boldsymbol{i}}+h]:h\in H_t\}$.
Indeed, if $h\in H_t$, then $h\in J^{2e}$, and therefore
$\pi([u_{t,\boldsymbol{i}}+h]) = \langle\overline{u}_{t,\boldsymbol{i}}\rangle$.
This proves one inclusion. Conversely, suppose that
$\pi([a]) = \langle\overline{u}_{t,\boldsymbol{i}}\rangle$. After
multiplying $a$ by a suitable unit of $K$, we may assume that
$\overline{a} = \overline{u}_{t,\boldsymbol{i}}$. The $s_t$th
coordinate $a_{s_t}$ then satisfies $a_{s_t}+J = 1+J$, so it is a
unit. Multiplying $a$  by $a_{s_t}^{-1}$ (which is congruent to $1$ modulo $J$), we may further assume that $a_{s_t} = 1$ without
changing its reduction modulo $J$. It follows that
$h := a-u_{t,\boldsymbol{i}}$ belongs to $J^{2e}$ and, since both
vectors $a$ and $u_{t,\boldsymbol{i}}$ have $s_t$th coordinate equal
to $1$, $h_{s_t} = 0$. Thus $h\in H_t$, and
$[a] = [u_{t,\boldsymbol{i}}+h]\in C(H_t,u_{t,\boldsymbol{i}})$.
This proves the claimed equality.

The map $H_t\to C(H_t,u_{t,\boldsymbol{i}})$ given by
$h\mapsto[u_{t,\boldsymbol{i}}+h]$ is injective. Indeed, if
$[u_{t,\boldsymbol{i}}+h] = [u_{t,\boldsymbol{i}}+h']$, then
$u_{t,\boldsymbol{i}}+h = \lambda(u_{t,\boldsymbol{i}}+h')$ for some
$\lambda\in K^\times$. Comparison of the $s_t$th coordinates gives
$\lambda = 1$, and hence $h = h'$. Since
$\dim_{\mathbb{F}_q}H_t = 2e-1$, every neighbour class has size
$q^{2e-1}$.

For fixed $t$, there are $q^{2e-t}$ choices of $\boldsymbol{i}$.
Therefore the total number of neighbour classes is
$$m = \sum_{t=1}^{2e}q^{2e-t} = \frac{q^{2e}-1}{q-1},
$$ which is precisely the number of points of $\operatorname{PG}(2e-1,q)$.
Since $mq^{2e-1} = q^{2e-1}(q^{2e}-1)/(q-1) = |V(Y(2e,K))|$, these
neighbour classes partition the vertex set, confirming that they are
exactly the canonical classes of the divisible design graph
$Y(2e,K)$.

\section{The neighbourhood structure of symplectic graphs}\label{sec:neighbourstruct}

 Let $C(H,u)$ be a neighbour class of
$\operatorname{PHG}(2e-1,K)$, let $[x]\in V(Y(2e,K))$, and fix a
representative $x\in V'$ of this vertex. Every vertex of $C(H,u)$ has a unique representation $[u+h]$, where $h\in H$. By the
adjacency rule for $Y(2e,K)$, such a vertex is adjacent to $[x]$ if
and only if $\beta(x,u+h)\in J\setminus\{0\}$.

For $h\in H$, we have $\beta(x,h)\in J$, and hence
$\beta(x,u+h)\equiv\beta(x,u)\pmod{J}$. Geometrically, the condition
$\beta(x,u)\in J$ means that the reductions $\overline{x}$ and
$\overline{u}$ are symplectically orthogonal in
$\operatorname{PG}(2e-1,q)$, or equivalently, that the neighbour
class $C(H,u)$ is orthogonal to the point $[x]$ in the quotient
geometry. It follows that if $\beta(x,u)\notin J$, then
$N([x])\cap C(H,u) = \varnothing$.

Suppose now that $\beta(x,u)\in J$, so that the neighbour classes
are orthogonal in the quotient geometry. Define
$\ell_x\colon J^{2e}\to J$ by $\ell_x(h) = \beta(x,h)$. By
\eqref{eq:beta-coeff},
$\ell_x(h) = \tau\bigl(\beta_0(\overline{x},\widehat{h})\bigr)$.
Thus $\ell_x$ is $\mathbb{F}_q$-linear and depends only on
$\overline{x}\in\mathbb{F}_q^{2e}$. For an $\mathbb{F}_q$-hyperplane
$H\leq J^{2e}$, write $\ell_{x,H} = \ell_x|_H$.

\begin{lemma}
Let $x\in V'$, let $H$ be a hyperplane of $J^{2e}$, and let
$u\in K^{2e}$. Suppose that $\beta(x,u)\in J$. For
$j\in J\setminus\{0\}$, define
$S_j(x;H,u) = \{h\in H:\beta(x,u+h) = j\}$.
Then the following assertions hold.
\begin{enumerate}[label = \textup{(\roman*)}]
\item If $\ell_{x,H}\neq 0$, then $|S_j(x;H,u)| = q^{2e-2}$.

\item If $\ell_{x,H} = 0$ and $\beta(x,u)\in J\setminus\{0\}$, then
$$|S_j(x;H,u)|
= \begin{cases}
q^{2e-1}, & \text{if}\quad j = \beta(x,u),\\
0, & \text{if}\quad j\neq \beta(x,u).
\end{cases}
$$
\item If $\ell_{x,H} = 0$ and $\beta(x,u) = 0$, then
$S_j(x;H,u) = \varnothing$.
\end{enumerate}
\end{lemma}

\begin{proof}
For every $j\in J\setminus\{0\}$,
$S_j(x;H,u) = \ell_{x,H}^{-1}\bigl(j-\beta(x,u)\bigr)$.
If $\ell_{x,H}\neq 0$, then it is a surjective $\mathbb{F}_q$-linear
map from the $(2e-1)$-dimensional space $H$ onto the
one-dimensional space $J$. Its kernel therefore has dimension
$2e-2$, and every fibre has size $q^{2e-2}$. This proves
\textup{(i)}.

If $\ell_{x,H} = 0$, then $\beta(x,u+h) = \beta(x,u)$ for every
$h\in H$. Assertions \textup{(ii)} and \textup{(iii)} follow.
\end{proof}

Since the map $h\mapsto[u+h]$ is a bijection from $H$ onto
$C(H,u)$, the sets $S_j(x;H,u)$ are pairwise disjoint for distinct
values of $j$. Because $|J\setminus\{0\}| = q-1$, the preceding
lemma gives
\begin{equation}\label{eq:class-neighbour-count}
|N([x])\cap C(H,u)|
= 
\begin{cases}
0,
&\text{if }\beta(x,u)\notin J,\\ 
(q-1)q^{2e-2},
&\text{if }\beta(x,u)\in J
 \text{ and }\ell_{x,H}\neq 0,\\ 
q^{2e-1},
&\text{if }\ell_{x,H} = 0
 \text{ and }\beta(x,u)\in J\setminus\{0\},\\ 
0,
&\text{if }\ell_{x,H} = 0
 \text{ and }\beta(x,u) = 0.
\end{cases}
\end{equation}

The four cases in \eqref{eq:class-neighbour-count} have a natural
Hjelmslev-geometric interpretation. The first condition
$\beta(x,u)\in J$ depends only on the reductions and records whether
the neighbour classes are orthogonal in the quotient projective
geometry. The second condition $\ell_{x,H}\neq 0$ records whether the
infinitesimal (nilpotent) part of the Hjelmslev structure contributes
nontrivially to the symplectic pairing.

The four cases in \eqref{eq:class-neighbour-count} are independent of
the chosen representative $x$ of $[x]$. Indeed, if $\lambda\in K^\times$,
then $\beta(\lambda x,u) = \lambda\beta(x,u)$ and
$\ell_{\lambda x,H} = \lambda\ell_{x,H}$. Multiplication by a unit
preserves membership in $J$, nonzero membership in $J$, equality to
zero, and the property that a linear map is zero. Hence replacing
$x$ by $\lambda x$ does not change which of the four cases in
\eqref{eq:class-neighbour-count} applies.

\section{Classification of the coefficient rings}
\label{sec:coeffrings}

Here we record the classification of the possible coefficient rings. For the structure theory of finite chain rings and Galois rings, see~\cite{McDonald,Serre,Wan}.

\medskip \noindent The following result is well-known in the theory of finite fields, see e.g.~\cite{Li-Ni}.

\begin{lemma} \label{coeff1}
For every prime $p$ and every positive integer $r$, there exists\footnote{Equivalently, there exists a polynomial of degree $r$ in $\mathbb{Z}[x]$ that is irreducible modulo $p$.} an irreducible polynomial $f(x)$ of degree $r$ in $\mathbb{Z}_p[x]$, and the unique finite field $\mathbb{F}_q$ of order $q = p^r$ is isomorphic to the quotient ring $\mathbb{Z}_p[x]/(f(x))$.
\end{lemma}

\medskip \noindent  For every ring $R$ with identity element $1$ and any polynomial $f(x) = \sum_{k \in \mathbb{N}} a_k x^k \in \mathbb{Z}[x]$, we define
\[ f_R(x) := \sum_{k \in \mathbb{N}} (a_k \cdot 1) x^k \in R[x], \]
where $0 \cdot 1 = 0$, $a_k \cdot 1 = \underbrace{1 + \cdots + 1}_{a_k \text{ summands}}$ for $a_k > 0$ and $a_k \cdot 1 = - (-a_k) \cdot 1$ for $a_k < 0$.

\medskip \noindent The following three results are taken from~\cite{Ragh} (see Theorem~2, Corollaries~2 \&~3 and page~207).

\begin{lemma} \label{coeff2}
Let $R$ be a finite ring with multiplicative identity $1 \neq 0$ whose zero-divisors, including $0$, form an additive group $J$. Then
\begin{enumerate}
  \item[(i)] $J$ is the Jacobson radical of $R$;
  \item[(ii)] $|R| = p^{nr}$ and $|J| = p^{(n-1)r}$ for some prime $p$ and some $n,r \in \mathbb{N}^\ast$;
  \item[(iii)] $J^n = (0)$;
  \item[(iv)] $\operatorname{char}(R) = p^k$ for some integer $k$ with $1 \leq k \leq n$;
  \item[(v)] if $\operatorname{char}(R) = p^n$, then $R$ is commutative.
\end{enumerate}
\end{lemma}

\begin{lemma} \label{coeff3}
Let $R$, $J$, $p$, $k$, $n$ and $r$ be as in Lemma~\ref{coeff2}, and let $f(x)$ be a monic polynomial of degree $r$ in $\mathbb{Z}[x]$ which is irreducible modulo $p$ and not congruent to $x$ modulo $p$ if $r=1$. Then
\begin{itemize}
  \item the equation $f_R(x) = 0$ has at least one solution $\lambda \in R$ which is invertible;
  \item the subring generated by $\lambda$ contains $p^{kr}$ elements and is isomorphic to the quotient ring $\mathbb{Z}[x]/(f(x),p^k)$.
\end{itemize}
\end{lemma}

\begin{lemma} \label{coeff4}
Let $r, n$ be positive integers, let $p$ be a prime and let $f(x)$ be a monic polynomial of degree $r$ in $\mathbb{Z}[x]$ which is irreducible modulo $p$ and not congruent to $x$ modulo $p$ if $r=1$. Then the quotient ring $R=\mathbb{Z}[x]/(f(x),p^n)$ satisfies all the conditions of Lemma~\ref{coeff2} with $k = n$ and $J=p R$.
\end{lemma}

\medskip \noindent  The ring $GR(p^n, r) := \mathbb{Z}[x] / (f(x),p^n)$ is called the \emph{Galois ring} of order $p^{nr}$ and characteristic $p^n$. It was also shown in~\cite{Ragh} that the isomorphism type of this ring only depends on $p$, $n$ and $r$, and not on the particular polynomial $f(x)$.

\begin{proposition}
Let $K$ be a finite commutative ring with identity having a unique nonzero proper ideal $J$, and suppose that $K/J\cong\mathbb{F}_q$, where $q = p^r$. Then $K$ is isomorphic to exactly one of $\mathbb{F}_q[\varepsilon]/(\varepsilon^2)$ or $\operatorname{GR}(p^2,r)$.  The first ring has characteristic $p$, whereas the second has characteristic $p^2$.
\end{proposition}
\begin{proof}
Recall that $K$ is a finite commutative ring with identity $1 \neq 0$ having a unique non-zero proper ideal $J$. As $J$ is a maximal ideal, $K$ is a local ring for which $K/J$ is a finite field isomorphic to $\mathbb{F}_q$ for some prime power $q$. We call $K/J$ the \emph{residue field}.

If $a \in K \setminus J$, then $(a)$ necessarily equals $K$ and so $a$ is invertible, in particular $a$ is not a zero-divisor. If $a \in J \setminus \{0\}$, then as $(a) \subseteq J$, there exist distinct $k_1, k_2 \in K$ such that $a k_1 = a k_2$, i.e.\ $a(k_1 - k_2) = 0$, showing that $a$ is a zero-divisor.

For an element $j \in J \setminus \{ 0 \}$, the annihilator $A_j := \mathrm{Ann}_K(j) = \{ \rho \in K \, : \, j \rho = 0 \}$ is thus contained in $J$. The ideal $jK$ necessarily coincides with $J$, and so for every $j' \in J$, the elements $k \in K$ for which $jk=j'$ form an additive coset of $A_j$, implying that $|K| = |A_j| \cdot |J|$. As $1 < |J| < |K|$ and $A_j$ is an ideal, we thus see that $A_j=J$. Hence, $|K| = |J|^2$ and $J^2 = (0)$. The pair $(R, J) := (K, J)$ also satisfies all conditions of Lemma~\ref{coeff2}, and thus we know that there exists a prime $p$ and integers $n$ and $r$ such that $|K| = p^{nr}$ and $|J| = p^{(n-1)r}$. As $|K| = |J|^2$, necessarily $n=2$. Also, $q = |K| / |J| = p^{nr}/p^{(n-1)r}=p^r$.

By Lemma~\ref{coeff2}(iv), $\operatorname{char}(K) \in \{p, p^2\}$. Let $f(x) \in \mathbb{Z}[x]$ be a monic polynomial as in Lemma \ref{coeff3}, and let $\lambda \in K$ be an invertible solution of $f_K(x)=0$, which exists by Lemma \ref{coeff3}. If $\operatorname{char}(K) = p^2$, then by Lemma~\ref{coeff3} (with $k=2$) the subring generated by $\lambda$ has $p^{2r} = |K|$ elements, hence equals $K$, and is isomorphic to $\mathbb{Z}[x]/(f(x), p^2) = GR(p^2,r)$.

Suppose therefore that $\operatorname{char}(K) = p$. By Lemma~\ref{coeff3}, the subring $F$ generated by $\lambda$ is isomorphic to the quotient ring $\mathbb{Z}[x]/(f(x),p) \cong \mathbb{Z}_p[x]/(f(x)) \cong \mathbb{F}_{p^r} \cong \mathbb{F}_q$. 

As $F \cap J = \{0\}$ and $|K| = |F| \cdot |J|$, $K$ is a direct sum $F \oplus J$ of the $F$-vector spaces $F$ and $J$ (with scalar multiplications inherited from $K$). Choosing an $\varepsilon \in J \setminus \{ 0 \}$, we have $\varepsilon^2 = 0$ because $J^2 = 0$, and so the map $F[x]/(x^2) \to K$; $a + bx \mapsto a + b\varepsilon$, is an isomorphism, showing that $K \cong \mathbb{F}_q[x]/(x^2)$.

Note also that the Galois ring $GR(p^2, r)$ and the ring $\mathbb{F}_q[x]/(x^2)$ have unique non-zero proper ideals, namely $(p)$ and $(x)$, respectively. As $GR(p^2, r)$ has characteristic $p^2$ and $\mathbb{F}_q[x]/(x^2)$ has characteristic $p$, both rings are also nonisomorphic.
\end{proof}

\medskip \noindent Thus, for a fixed residue field $\mathbb{F}_q$, there are precisely two possible coefficient-ring types in the present ring-theoretic setting. Both rings $\mathbb{F}_q[\varepsilon]/(\varepsilon^2)$ and $\operatorname{GR}(p^2,r)$ are finite chain rings: their ideals form a chain $0 \subset J \subset K$. This justifies the terminology used in Section~\ref{sec:hjelmslev}.

\bigskip \noindent \textbf{Remarks.} $(1)$ An alternative argument to show that $J^2=0$ goes as follows. Since $J^2$ is an ideal contained in $J$, either $J^2 = 0$ or $J^2 = J$, but the latter possibility is excluded by Nakayama's lemma. Indeed, since $J$ is a finitely generated module over the local ring $K$, the equality $J^2 = J$ would imply that $J = (0)$, a contradiction.

$(2)$ In the case that $\operatorname{char}(K) = p$, the existence of a subfield $F \cong \mathbb{F}_q$ also follows from Cohen's coefficient field theorem~\cite[Theorem~9]{C46}.

\section{Non-isomorphism of two symplectic graphs} \label{sec:noniso}

In this section, we prove that the graphs $Y(2e,K_1)$ and $Y(2e,K_2)$ are not isomorphic when $K_1 = \mathbb{F}_q[\varepsilon]/(\varepsilon^2)$ and $K_2 = \operatorname{GR}(p^2,f)$, where $q=p^f$ and $e\geq 2$. 
We retain the notation introduced above. 

Recall from the preceding sections that the reduction map
$$\pi:V\longrightarrow \operatorname{PG}(2e-1,q)$$
has as its fibres the neighbour classes. 
 Each fibre consists of the
vertices of $Y(2e,K)$ represented by vectors whose nonzero
reductions span a fixed one-dimensional subspace of
$\mathbb{F}_q^{2e}$.
Moreover, the neighbour-class partition is determined by
the graph structure: vertices in the same class have
$\lambda_1$ common neighbours, whereas vertices in distinct classes have $\lambda_2$ common neighbours, with $\lambda_1\ne\lambda_2$.

For $a\in V'$, write
$[a] = \{\lambda a : \lambda \in K^\times\}$. 
This is precisely the set of all vector representatives in $V'$ of the projective Hjelmslev point $[a]$.

For a point $P=\langle x\rangle\in\operatorname{PG}(2e-1,q)$, define the fibre
$$F_P=\{a\in V':\langle\overline a\rangle=P\}.$$ 
Thus $F_P$ is the set of vector representatives of the neighbour class
corresponding to $P$.

In the sequel, we suppose that $\mathcal T$ is a subset of $V'$ satisfying the following conditions:

\begin{itemize}
\item[(R1)] $\mathcal T$ is a union of sets of the form $[a]$ with $a\in V'$;

\item[(R2)] $\mathcal T\cap F_P\neq\varnothing$ for every $P\in\operatorname{PG}(2e-1,q)$;

\item[(R3)] for all $a,b\in\mathcal T$, $\beta(a,b)\in\{0\}\cup(K\setminus J).$
\end{itemize}

Notice that if $\beta(a,b)=0$, then $\beta_0(\overline a,\overline b)=0$, whereas if $\beta(a,b)\in K\setminus J$, then $\beta_0(\overline a,\overline b)\neq0$.

\begin{lemma}\label{lem:orbit}
Suppose that $\mathcal T\subseteq V'$ satisfies {\rm(R1)--(R3)}.
Then, for every $P\in\operatorname{PG}(2e-1,q)$, the intersection
$\mathcal T\cap F_P$ is a single $K^\times$-orbit $[a]$ for some $a\in F_P$.
\end{lemma}

\begin{proof}
By (R1) and (R2), the intersection $\mathcal T\cap F_P$ contains 
at least one $K^\times$-orbit. Suppose, for a contradiction, that it contains two distinct orbits
$[a]$ and $[b]$, where $a,b\in F_P$ and $b\not\sim a$.

Replacing $b$ by a suitable scalar multiple in $K^\times$, we may assume that $\overline{b} = \overline{a}$.
Thus $b-a\in J^{2e}$.
Since $J=\rho K$, we may write $b=a+\rho c$
for some $c\in K^{2e}$.

Suppose first that $\overline c$ is a scalar multiple of $\overline a$. Then
$\overline c=\lambda\overline a$
for some $\lambda\in\mathbb F_q$. Choose a lift
$\widetilde\lambda\in K$. We then have
$c-\widetilde\lambda a\in J^{2e}$,
so $c=\widetilde\lambda a+h$ for some $h\in J^{2e}$.
Consequently,
$$b=a+\rho c
=(1+\widetilde\lambda\rho)a+\rho h
=(1+\widetilde\lambda\rho)a,$$
because $\rho h\in J^2=0$. Since
$1+\widetilde\lambda\rho$ is a unit, this implies $b\sim a$,
contrary to our assumption.

Therefore $\overline c$ is not a scalar multiple of
$\overline a$. Hence $\overline a$ and $\overline c$ are
linearly independent over $\mathbb F_q$.

Since $\beta_0$ is nondegenerate, there exists
$w\in\overline a^{\,\perp}$
such that $\beta_0(\overline c,w)\neq0$.
Indeed, otherwise $\overline c$ would belong to
$(\overline a^{\,\perp})^\perp = \langle\overline a\rangle$,
contrary to the linear independence of $\overline a$ and
$\overline c$.

By (R2), choose $d\in\mathcal T\cap F_{\langle w\rangle}$.
Since $\beta_0(\overline a,\overline d)=0$, condition (R3) implies
$\beta(a,d)=0$. Similarly, $\beta(b,d)=0$. Hence
$$0=\beta(b,d)=\beta(a+\rho c,d)=\rho\,\beta(c,d).$$ 
Because $\operatorname{Ann}_K(\rho)=J$, this implies
$\beta(c,d)\in J$, and therefore
$\beta_0(\overline c,\overline d)=0$.
This contradicts the choice of $w$, since
$\langle\overline d\rangle=\langle w\rangle$ and
$\beta_0(\overline c,w)\neq 0$.
\end{proof}

By Lemma~\ref{lem:orbit}, for every $ P\in\operatorname{PG}(2e-1,q)$, there is a unique $K^\times$-orbit
$[a_P]\subseteq\mathcal T\cap F_P$. The map $f$ sending $P$ to $[a_P]$ defines an injection 
from the point set of $\operatorname{PG}(2e-1,q)$ into the point set of $\operatorname{PHG}(2e-1,K)$.
\medskip

The following lemma is the key geometric step.

\begin{lemma}\label{lem:geometric}
The map $f$ sends every line of $\operatorname{PG}(2e-1,q)$ into a line of
$\operatorname{PHG}(2e-1,K)$.
\end{lemma}

\begin{proof}
Let $L$ be a line of $\operatorname{PG}(2e-1,q)$ and let
$U_0\leq\mathbb{F}_q^{2e}$ be the corresponding two-dimensional
vector subspace. Thus the points of $L$ are the one-dimensional
subspaces of $U_0$.

Since $\beta_0$ is nondegenerate, the orthogonal complement
$$
U_0^\perp=\{y\in\mathbb{F}_q^{2e}:\beta_0(x,y)=0
\text{ for all }x\in U_0\}
$$
has dimension $2e-2$. Choose a basis $w_1,\ldots,w_{2e-2}$ of
$U_0^\perp$.

For each $i$, let $Q_i=\langle w_i\rangle$ be the corresponding
point of $\operatorname{PG}(2e-1,q)$. By (R2), choose
$d_i\in\mathcal{T}\cap F_{Q_i}$. Then the reductions
$\overline{d}_1,\ldots,\overline{d}_{2e-2}$ are nonzero scalar
multiples of $w_1,\ldots,w_{2e-2}$, respectively. Consequently,
they are linearly independent over $\mathbb{F}_q$.

Because $K$ is local, a family of vectors in $K^{2e}$ whose
reductions are linearly independent over $K/J$ is linearly
independent over $K$ and can be extended to a $K$-basis of
$K^{2e}$. Hence
$D=\langle d_1,\ldots,d_{2e-2}\rangle_K$
is a free direct summand of $K^{2e}$ of rank $2e-2$.

Let
$$D^\perp=\{z\in K^{2e}:\beta(z,d)=0
\text{ for every }d\in D\}.$$
Consider the $K$-linear map
$\Phi\colon K^{2e}\to D^*$ defined by
$\Phi(z)(d)=\beta(z,d)$. Because $\beta$ is nondegenerate, the
induced map $K^{2e}\to(K^{2e})^*$ is an isomorphism. Since
$D$ is a direct summand of $K^{2e}$, the restriction map
$(K^{2e})^*\to D^*$ is surjective. Hence $\Phi$ is surjective.
Its kernel is $D^\perp$, so there is an exact sequence
$$
0\longrightarrow D^\perp\longrightarrow K^{2e}
\overset{\Phi}{\longrightarrow}D^*\longrightarrow 0.
$$
Since $D^*$ is a free module, this sequence splits. Thus
$D^\perp$ is a direct summand of $K^{2e}$, and hence a finitely
generated projective $K$-module. Because $K$ is local, every
finitely generated projective module over $K$ is free.
It follows that
$D^\perp$ is free of rank $2e-(2e-2)=2$. 
The unimodular vectors of $D^\perp$, modulo multiplication by
$K^\times$, therefore form the points of a projective Hjelmslev
line.

We now show that $f(L)$ is contained in this line. Let
$P=\langle x\rangle$ be any point of $L$, and let
$a_x\in\mathcal{T}\cap F_P$ be
a of representative
the orbit selected by
Lemma~\ref{lem:orbit}. Since $x\in U_0$ and $w_i\in U_0^\perp$, we
have $\beta_0(\overline{a_x},\overline{d_i})=0$. 
By reduction modulo $J$, this implies $\beta(a_x,d_i)\in J$. On the other hand,
$a_x,d_i\in\mathcal{T}$, so (R3) gives
$\beta(a_x,d_i)\in\{0\}\cup(K\setminus J)$. The only element
belonging to both $J$ and $\{0\}\cup(K\setminus J)$ is $0$. Hence
$\beta(a_x,d_i)=0$ for every $i$, which means $a_x\in D^\perp$.

Since $P\in L$ was arbitrary, every point $f(P)=[a_x]$ belongs to
the projective Hjelmslev line determined by $D^\perp$. Therefore
$f(L)$ is contained in a line of $\operatorname{PHG}(2e-1,K)$.
\end{proof}

We shall also use the fact that two Hjelmslev points having distinct
reductions are distant and determine a unique Hjelmslev line.
Consequently, if a source line contains two distinct points $P$
and $Q$, then the Hjelmslev line containing its image under $f$
is the unique Hjelmslev line through $f(P)$ and $f(Q)$.

Since $e\geq 2$, the projective space
$\operatorname{PG}(2e-1,q)$ contains a projective plane. Choose a
projective frame $P_1,P_2,P_3,P_4$ in such a plane, so that
$P_4$ does not lie on any of the lines $P_1P_2$, $P_1P_3$,
$P_2P_3$.

Choose representatives $x_1,x_2,x_3\in V'$ of
$f(P_1),f(P_2),f(P_3)$, respectively. Since $P_1,P_2,P_3$ are
noncollinear, the vectors
$\overline{x}_1,\overline{x}_2,\overline{x}_3$ are linearly
independent over $\mathbb{F}_q$, and hence $x_1,x_2,x_3$ are
$K$-linearly independent. They extend to a $K$-basis of
$K^{2e}$, so $E=\langle x_1,x_2,x_3\rangle_K$ is a free direct
summand of $K^{2e}$ of rank $3$.

Let $Q=P_1P_2\cap P_3P_4$. By Lemma~\ref{lem:geometric}, $f(Q)$ lies
on the Hjelmslev line through $f(P_1)$ and $f(P_2)$, and hence
has a representative in $\langle x_1,x_2\rangle_K$. Since
$P_3,Q,P_4$ are collinear (they lie on the line $P_3P_4$),
Lemma~\ref{lem:geometric} implies that $f(P_3),f(Q),f(P_4)$ lie on a
common Hjelmslev line. Because $f(P_3)=[x_3]$ and
$f(Q)\in\langle x_1,x_2\rangle_K$, the point $f(P_4)$ has a
representative in $E$. Write this representative as
$y_4=c_1x_1+c_2x_2+c_3x_3$.

Since $P_1,P_2,P_3,P_4$ form a projective frame, no three of them
are collinear. This implies that each $\overline{c}_i$ is nonzero
in $\mathbb{F}_q$, so each $c_i$ is a unit in $K$. 
Indeed, modulo $J$,
$$\overline{x}_4
= \overline{c}_1\overline{x}_1+
\overline{c}_2\overline{x}_2+
\overline{c}_3\overline{x}_3.$$
If, for example, $\overline c_1=0$, then $P_4$ lies on $P_2P_3$, contrary to the frame property. The same argument applies to the other coefficients. Since $K$ is local, nonzero residues are units.

Replacing
$x_i$ by $c_ix_i$ for $i=1,2,3$, we obtain
$f(P_1)=[x_1]$, $f(P_2)=[x_2]$, $f(P_3)=[x_3]$, and $f(P_4)=[x_1+x_2+x_3]$.

By Lemma~\ref{lem:geometric}, every point of the source line
$P_1P_2$ has an image on the Hjelmslev line represented by
$\langle x_1,x_2\rangle_K$.

Let $P\in P_1P_2\setminus\{P_1\}$. Choose a unimodular representative $v=u_1x_1+u_2x_2$
of $f(P)$. Since $P\neq P_1$, the coefficient
$\overline u_2$ is nonzero. Hence $u_2\in K^\times$, and after
multiplying $v$ by $u_2^{-1}$, we obtain a representative of
the form $\alpha x_1+x_2$ for some $\alpha\in K$.

This normalized representative is unique. Indeed, if
$[\alpha x_1+x_2]=[\alpha' x_1+x_2]$, then
$\alpha x_1+x_2 = \lambda(\alpha'x_1+x_2)$
for some $\lambda\in K^\times$. Since $x_1,x_2$ are
$K$-linearly independent, comparison of the $x_2$-coefficients
gives $\lambda=1$, and comparison of the $x_1$-coefficients
then gives $\alpha=\alpha'$.

Define
$$
A = \{\alpha\in K : f(P)=[\alpha x_1+x_2]
\text{ for some }P\in P_1P_2\setminus\{P_1\}\}.
$$
Equivalently,
$$
\{f(P):P\in P_1P_2\} = \{[\alpha x_1+x_2]:\alpha\in A\}\cup\{[x_1]\}.
$$

For each $\alpha\in A$, let $P_\alpha$ be the unique point of
the source line $P_1P_2$ satisfying
$f(P_\alpha)=[\alpha x_1+x_2]$.
Writing $\overline\alpha$ for the image of $\alpha$ in
$K/J\cong\mathbb F_q$, we have
$P_\alpha = \left\langle\overline\alpha\,\overline x_1+\overline x_2\right\rangle$.

We claim that if $\alpha\in A$ then $\alpha+1\in A$.

Fix $\alpha\in A$. Set
$Q_1=P_1P_4\cap P_2P_3$.
In source coordinates,
$Q_1 = \left\langle\overline x_2+\overline x_3\right\rangle$.
By Lemma~\ref{lem:geometric}, $f(Q_1)$ lies on both Hjelmslev
lines $f(P_1)f(P_4)$ and $f(P_2)f(P_3)$. Inside $E$, these
lines are represented by
$\langle x_1,x_1+x_2+x_3\rangle_K$ and
$\langle x_2,x_3\rangle_K$,
respectively. Their intersection is
$\langle x_2+x_3\rangle_K$.
Therefore $f(Q_1)=[x_2+x_3]$.

The source line $P_\alpha Q_1$ meets $P_1P_3$ in the point
$ 
R_\alpha =
\left\langle
\overline\alpha\,\overline x_1-\overline x_3
\right\rangle.
$ 
By Lemma~\ref{lem:geometric}, $f(R_\alpha)$ belongs both to the
Hjelmslev line through $f(P_\alpha)$ and $f(Q_1)$ and to the
Hjelmslev line through $f(P_1)$ and $f(P_3)$. The corresponding
rank-two submodules are
$\langle\alpha x_1+x_2,x_2+x_3\rangle_K$
and
$\langle x_1,x_3\rangle_K$.
Their intersection is
$
\langle-\alpha x_1+x_3\rangle_K.
$
Hence
$
f(R_\alpha)=[-\alpha x_1+x_3].
$

The source line $R_\alpha P_4$ meets $P_1P_2$ in the point
$
S_\alpha
=
\left\langle
\overline{\alpha+1}\,\overline x_1+\overline x_2
\right\rangle.
$
By Lemma~\ref{lem:geometric}, $f(S_\alpha)$ belongs both to the
Hjelmslev line through $f(R_\alpha)$ and $f(P_4)$ and to the
Hjelmslev line through $f(P_1)$ and $f(P_2)$. The corresponding
rank-two submodules are
$\langle-\alpha x_1+x_3,x_1+x_2+x_3\rangle_K$ and
$\langle x_1,x_2\rangle_K$.
Their intersection is
$\langle(\alpha+1)x_1+x_2\rangle_K$.
Therefore
$f(S_\alpha)=[(\alpha+1)x_1+x_2]$.

Since $S_\alpha\in P_1P_2$, the definition of $A$ now gives
$\alpha+1\in A$.

The set $A$ is nonempty because the source line $P_1P_2$
contains points other than $P_1$. Starting with any
$\alpha\in A$, induction gives
$\alpha+n\in A$
for every nonnegative integer $n$. In particular,
$\alpha+p\in A$.

Now suppose that
$K=\operatorname{GR}(p^2,f)$.
Then $J=pK$, so $p\in J$. Consequently, the two vectors
$
\alpha x_1+x_2
\qquad\text{and}\qquad
(\alpha+p)x_1+x_2
$
have the same reduction and therefore belong to the same fibre
$F_P$. Both corresponding $K^\times$-orbits are contained in
$\mathcal T$. By Lemma~\ref{lem:orbit}, these two orbits must
coincide. Hence
$
\alpha x_1+x_2
=
\lambda\bigl((\alpha+p)x_1+x_2\bigr)
$
for some $\lambda\in K^\times$.

Since $x_1,x_2$ are part of a $K$-basis of $K^{2e}$,
comparison of the $x_2$-coefficients gives $\lambda=1$, and
comparison of the $x_1$-coefficients then gives
$\alpha=\alpha+p$.
Thus $p=0$ in $K$, which is impossible because
$\operatorname{GR}(p^2,f)$ has characteristic $p^2$.

Therefore no subset $\mathcal T$ satisfying {\rm(R1)--(R3)}
exists when $K=\operatorname{GR}(p^2,f)$.

For the dual-number ring
$K=\mathbb F_q[\varepsilon]/(\varepsilon^2)$,
let
$$
\mathcal T =
\bigcup_{x\in\mathbb F_q^{2e}\setminus\{\mathbf0\}}K^\times x.
$$
This set satisfies (R1) by definition. It satisfies (R2) because
every fibre contains a constant representative $x$ of its
projective reduction.

Finally, let
$a=\lambda x,\qquad b=\mu y$,
where $\lambda,\mu\in K^\times$ and
$x,y\in\mathbb F_q^{2e}\setminus\{\mathbf0\}$. Then
$\beta(a,b)=\lambda\mu\,\beta_0(x,y)$.
If $\beta_0(x,y)=0$, then $\beta(a,b)=0$. If
$\beta_0(x,y)\neq0$, then
$\beta_0(x,y)\in\mathbb F_q^\times$ is a unit of $K$, and hence
$\beta(a,b)\in K^\times\subseteq K\setminus J$.
Thus (R3) also holds.

\begin{lemma}\label{lem:transversal}
Let $\mathcal S$ be a transversal of the neighbour classes, and
let $\mathcal T\subseteq V'$ be the union of the
$K^\times$-orbits corresponding to the points of $\mathcal S$.
Then $\mathcal S$ is independent in $Y(2e,K)$ if and only if
$\mathcal T$ satisfies {\rm(R1)--(R3)}. Consequently, an
independent transversal exists for $K_1$, but not for $K_2$.
\end{lemma}

\begin{proof}
Because $\mathcal S$ is a transversal, the corresponding union
$\mathcal T$ of $K^\times$-orbits satisfies (R1) and (R2), and
it contains exactly one orbit over each point of
$\operatorname{PG}(2e-1,q)$.

Suppose first that $\mathcal S$ is independent. If
$a,b\in\mathcal T$, then either $[a]=[b]$, in which case
$\beta(a,b)=0$, or $[a]\neq[b]$. In the latter case, the
corresponding vertices belong to the independent set $\mathcal S$
and hence are nonadjacent. By the definition of adjacency in
$Y(2e,K)$, this means that
$\beta(a,b)\notin J\setminus\{0\}$.
Therefore
$\beta(a,b)\in\{0\}\cup(K\setminus J)$,
so (R3) holds.

Conversely, suppose that $\mathcal T$ satisfies (R3). For any
two distinct vertices $[a],[b]\in\mathcal S$, we then have
$\beta(a,b)\notin J\setminus\{0\}$.
Thus $[a]$ and $[b]$ are not adjacent in $Y(2e,K)$.
Therefore $\mathcal S$ is independent.

For $K_1$, the subset $\mathcal T$ constructed above satisfies
(R1)--(R3). By Lemma~\ref{lem:orbit}, it contains exactly one
$K^\times$-orbit in every fibre, so these orbits determine a
transversal $\mathcal S$. By the equivalence just proved,
$\mathcal S$ is independent.

For $K_2$, no subset $\mathcal T$ satisfying (R1)--(R3)
exists. Hence $Y(2e,K_2)$ has no independent transversal.
\end{proof}

\begin{theorem}
Let $K_1=\mathbb{F}_q[\varepsilon]/(\varepsilon^2)$, 
$K_2=\operatorname{GR}(p^2,f)$, where $q=p^f$.
If $e\geq 2$, then $Y(2e,K_1)$ is non-isomorphic to $Y(2e,K_2)$.
\end{theorem}

\begin{proof}
By Theorem~\ref{thm:BG-param}, the parameters
$\lambda_1$ and $\lambda_2$ are distinct, and two vertices of
$Y(2e,K)$ lie in the same neighbour class if and only if they
have $\lambda_1$ common neighbours. Thus the neighbour-class
partition is determined by the graph structure, and every graph
isomorphism preserves this partition.

Consequently, a graph isomorphism maps a transversal of the
neighbour classes to a transversal of the neighbour classes. Since
a graph isomorphism also preserves adjacency, it maps an
independent transversal to an independent transversal.
By Lemma~\ref{lem:transversal}, $Y(2e,K_1)$ has an independent
transversal, whereas $Y(2e,K_2)$ does not. Therefore,
these graphs cannot be isomorphic. 
\end{proof}

\section{Identification of a symplectic graph with a graph from affine designs}\label{sec:identification}

We now show that $Y(2e,K)$ is isomorphic to a graph derived from collection of affine
designs in Construction~\ref{Con1}. 

Recall that each neighbour class of
$\operatorname{PHG}(2e-1,K)$ has size $q^{2e-1}$, and that the number
of neighbour classes is $m = (q^{2e}-1)/(q-1)$.

\begin{proposition}\label{prop:affdesign-cl}
Each neighbour class of $\operatorname{PHG}(2e-1,K)$, viewed as a
canonical class of $Y(2e,K)$, carries the point--hyperplane affine
design with parameters $(q,q^{2e-3})$.
\end{proposition}

\begin{proof}
Let $C(H,u)$ be a neighbour class. The map
$\varphi_{H,u}\colon H\to C(H,u)$ given by $h\mapsto[u+h]$ is a
bijection. We transport the point--hyperplane affine design on the
$(2e-1)$-dimensional $\mathbb{F}_q$-space $H$ to $C(H,u)$ through
this bijection. Geometrically, this reflects the fact that each
neighbour class of $\operatorname{PHG}(2e-1,K)$ is naturally an
affine space of dimension $2e-1$ over $\mathbb{F}_q$.

A block is a coset of a hyperplane of $H$, and hence has size
$q^{2e-2}$. Every hyperplane of $H$ has index $q$, so its $q$ cosets
form a parallel class. The parallel classes are indexed by the
hyperplanes of $H$ through the origin. Consequently, the number of
parallel classes is $(q^{2e-1}-1)/(q-1)$.

Two blocks from distinct parallel classes are cosets $a+L$ and
$b+M$ for distinct hyperplanes $L$ and $M$ of $H$. Since $L\neq  M$,
we have $L+M = H$, and hence the two cosets intersect. Their
intersection is a coset of $L\cap M$. Moreover,
$\dim(L\cap M) = 2e-3$, so two blocks from distinct parallel classes
intersect in $q^{2e-3}$ points. Since $q^2q^{2e-3} = q^{2e-1}$ and
$qq^{2e-3} = q^{2e-2}$, the resulting affine design has parameters
$(q,q^{2e-3})$.
\end{proof}

Let $\mathcal{C} = \{C_1,\ldots,C_m\}$, where $C_i = C(H_i,u_i)$,
be the canonical partition. As described in the preceding section,
the neighbour classes are naturally indexed by the points of
$\operatorname{PG}(2e-1,q)$: the class $C_i$ corresponds to the
projective point $\langle\overline{u}_i\rangle$.

For every $i$, let $s_i$ be the distinguished coordinate of the
canonical class representative $u_i$. Thus $(u_i)_{s_i} = 1$, and
$H_i = \{h\in J^{2e}:h_{s_i} = 0\}$. By the map
$\tau^{2e}\colon\mathbb{F}_q^{2e}\to J^{2e}$, we have
$\widehat{H}_i := (\tau^{2e})^{-1}(H_i) = \{\widehat{h}\in\mathbb{F}_q^{2e}:\widehat{h}_{s_i} = 0\}$.

Let $A = (A_{ij})$ be the incidence matrix of the point--hyperplane
design of $\operatorname{PG}(2e-1,q)$, where points and hyperplanes
are identified by the symplectic polarity induced by $\beta_0$. This
is a symmetric incidence matrix of a symmetric design with parameters
$$\left(
\frac{q^{2e}-1}{q-1},
\frac{q^{2e-1}-1}{q-1},
\frac{q^{2e-2}-1}{q-1}
\right).
$$ We recall that $A_{ij} = 1$ if and only if
$\beta_0(\overline{u}_i,\overline{u}_j) = 0$, or equivalently,
$\beta(u_i,u_j)\in J$. Geometrically, this means that the neighbour
classes $C_i$ and $C_j$ are orthogonal in the quotient projective
geometry $\operatorname{PG}(2e-1,q)$. Since $\beta_0$ is alternating,
$A_{ii} = 1$ for every $i$.

For $r\in[2e]$, let $r^\ast$ denote its symplectic partner:
$$ r^\ast = 
\begin{cases}
r+e,&\text{if }r\leq e,\\
r-e,&\text{if }r>e.
\end{cases}
$$ We also write $\mathbf{e}_r$ for the $r$th standard basis vector of
$\mathbb{F}_q^{2e}$.

For $i,j\in[m]$ with $A_{ij} = 1$, define
$\psi_{i,j}\colon H_i\to J$ by $\psi_{i,j}(h) = \beta(h,u_j)$.

We first determine the parallel class associated with the diagonal
entry $A_{ii}$.

\begin{lemma}\label{lem:diag-class}
For every $i\in[m]$, the linear functional $\psi_{i,i}$ is nonzero,
and, for distinct $h,h'\in H_i$, we have
$[u_i+h]\sim_Y [u_i+h']$ if and only if $\psi_{i,i}(h)\neq \psi_{i,i}(h')$.
Moreover, under the bijection $h\mapsto[u_i+h]$, the fibres of
$\psi_{i,i}$ yield one parallel class of the affine design on $C_i$.
For every $h\in H_i$, the image of the fibre containing $h$ under
this bijection consists of $[u_i+h]$ together with all its
non-neighbours within $C_i$.
\end{lemma}

\begin{proof}
The vector in $H_i$ having $\rho$ in coordinate $s_i^\ast$ and zero
elsewhere is mapped by $\psi_{i,i}$ to $\pm\rho$. Hence
$\psi_{i,i}\neq  0$, so its fibres are the cosets of the hyperplane
$\ker(\psi_{i,i})$ and form a parallel class.

For $h,h'\in H_i$, the relations $J^2 = 0$ and $\beta(u_i,u_i) = 0$ give
$$\beta(u_i+h,u_i+h')
= \beta(h,u_i)-\beta(h',u_i)
= \psi_{i,i}(h)-\psi_{i,i}(h').
$$ This value lies in $J$, and it is nonzero precisely when
$\psi_{i,i}(h)\neq \psi_{i,i}(h')$, proving the result.
\end{proof}

We next establish that all the functionals associated with the nonzero
entries of $A$ are nonzero.

\begin{lemma}
The functional $\psi_{i,j}$ is nonzero for every $i,j\in[m]$ with $A_{ij} = 1$.
\end{lemma}

\begin{proof}
The case $i = j$ follows from Lemma~\ref{lem:diag-class}. Suppose
that $i\neq  j$ and that $\psi_{i,j} = 0$. By \eqref{eq:beta-coeff},
$\beta_0(\widehat{h},\overline{u}_j) = 0$ for every
$\widehat{h}\in\widehat{H}_i$.

Hence $\overline{u}_j\in\widehat{H}_i^{\perp_{\beta_0}}$. Since
$\widehat{H}_i = \{\widehat{h}\in\mathbb{F}_q^{2e}:\widehat{h}_{s_i} = 0\}$,
we have
$\widehat{H}_i^{\perp_{\beta_0}} = \langle\mathbf{e}_{s_i^\ast}\rangle$.
Thus $\overline{u}_j = \alpha\mathbf{e}_{s_i^\ast}$ for some
$\alpha\in\mathbb{F}_q^\times$. Since $(\overline{u}_i)_{s_i} = 1$,
it follows that
$\beta_0(\overline{u}_i,\overline{u}_j) = \alpha\beta_0(\overline{u}_i,\mathbf{e}_{s_i^\ast}) = \pm\alpha\neq  0$,
contrary to $A_{ij} = 1$. Therefore $\psi_{i,j}\neq  0$.
\end{proof}

Since $J$ is one-dimensional over $\mathbb{F}_q$, each $\psi_{i,j}$ with $A_{ij} = 1$ is surjective. Its fibres are the $q$ cosets of
the hyperplane $\ker(\psi_{i,j})$ and, under the bijection
$h\mapsto[u_i+h]$, yield one parallel class of the affine design on
$C_i$.

We next show that, for fixed $i$, distinct indices in the support of
the $i$th row of $A$ yield distinct parallel classes.

\begin{lemma}\label{lem:distipar-cl}
Fix $i\in[m]$. If $A_{ij} = A_{ij'} = 1$ and $\psi_{i,j}$ and
$\psi_{i,j'}$ determine the same parallel class on $C_i$, then
$j = j'$.
\end{lemma}
\begin{proof}
Pulling the parallel class back to $H_i$, its unique block containing
$0$ is the kernel of the corresponding functional. Hence
$\ker(\psi_{i,j}) = \ker(\psi_{i,j'})$.

Since both functionals are nonzero and have one-dimensional codomain,
there exists an $\alpha\in\mathbb{F}_q^\times$ such that
$\psi_{i,j'} = \alpha\psi_{i,j}$.

By \eqref{eq:beta-coeff}, this implies
$\beta_0\bigl(\widehat{h},\overline{u}_{j'}-\alpha\overline{u}_j\bigr) = 0$ for every $\widehat{h}\in\widehat{H}_i$. Therefore
$\overline{u}_{j'}-\alpha\overline{u}_j$ belongs to
$\widehat{H}_i^{\perp_{\beta_0}} = \langle\mathbf{e}_{s_i^\ast}\rangle$,
so $\overline{u}_{j'}-\alpha\overline{u}_j = \gamma\mathbf{e}_{s_i^\ast}$ for some $\gamma\in\mathbb{F}_q$.

Since $A_{ij} = A_{ij'} = 1$, both $\overline{u}_j$ and
$\overline{u}_{j'}$ are orthogonal to $\overline{u}_i$. Consequently,
$0 = \beta_0\bigl(\overline{u}_i,\overline{u}_{j'}-\alpha\overline{u}_j\bigr) = \gamma\beta_0(\overline{u}_i,\mathbf{e}_{s_i^\ast})$.
Because the $s_i$th coordinate of $\overline{u}_i$ is $1$,
$\beta_0(\overline{u}_i,\mathbf{e}_{s_i^\ast}) = \pm 1$, and hence
$\gamma = 0$. Thus $\overline{u}_{j'} = \alpha\overline{u}_j$. The
two vectors represent the same projective point, so the corresponding
neighbour classes coincide. Therefore $j = j'$.
\end{proof}

Put $\kappa = (q^{2e-1}-1)/(q-1)$. The support of each row of $A$ has size $\kappa$, while Proposition~\ref{prop:affdesign-cl} shows
that the affine design on $C_i$ has exactly $\kappa$ parallel
classes. Hence Lemma~\ref{lem:distipar-cl} shows that, for every $i$,
the assignment $j\mapsto\text{the parallel class determined by }\psi_{i,j}$ is a bijection from the support of the $i$th row of $A$ onto the set
of parallel classes of the affine design on $C_i$.

For each $i$, label these parallel classes by $[\kappa]$. If
$A_{ij} = 1$, let $e(i,j)$ be the label of the parallel class
determined by the fibres of $\psi_{i,j}$, and if $A_{ij} = 0$, put
$e(i,j) = 0$. Then, for every $i$, the map $j\mapsto e(i,j)$ is a
bijection from the support of the $i$th row of $A$ onto $[\kappa]$.
Thus $L = (e(i,j))$ has the form required in
Construction~\ref{Con1}.

For $A_{ij} = 1$, denote by $\mathcal{B}_i^{e(i,j)}$ the parallel
class determined by the fibres of $\psi_{i,j}$. For $c\in J$, write
$B_{i,j}(c) = \{[u_i+h]\in C_i:\beta(h,u_j) = c\}$.

The blocks of $\mathcal{B}_i^{e(i,j)}$ are precisely the sets
$B_{i,j}(c)$, where $c\in J$. For $x\in C_i$, let
$B_i^{e(i,j)}(x)$ denote the unique block of
$\mathcal{B}_i^{e(i,j)}$ containing $x$.

For $i = j$, define $\sigma_{i,i}$ to be the identity map. By
Lemma~\ref{lem:diag-class}, for every $x\in C_i$, the block
$B_i^{e(i,i)}(x)$ consists precisely of $x$ together with all its
non-neighbours within $C_i$.

It remains to define the block bijections between distinct neighbour
classes. Let $i\neq  j$ with $A_{ij} = 1$, and put
$a_{ij} = \beta(u_i,u_j)\in J$. For $d\in J$, define
$D_{j,i}(d) = \{[u_j+h']\in C_j:\beta(u_i,h') = d\}$.
Since $\beta(u_i,h') = -\beta(h',u_i) = -\psi_{j,i}(h')$, the sets
$D_{j,i}(d)$, for $d\in J$, are precisely the blocks of the parallel
class $\mathcal{B}_j^{e(j,i)}$.

Define $\sigma_{i,j}\colon\mathcal{B}_i^{e(i,j)}\to\mathcal{B}_j^{e(j,i)}$ by
\begin{equation}\label{eq:sigma-definition}
\sigma_{i,j}\bigl(B_{i,j}(c)\bigr) = D_{j,i}(-a_{ij}-c)
\qquad(c\in J).
\end{equation}
The map $c\mapsto -a_{ij}-c$ is a bijection of $J$. Since the blocks
$B_{i,j}(c)$ and $D_{j,i}(d)$ are indexed uniquely by $c,d\in J$, it
follows that $\sigma_{i,j}$ is a well-defined bijection.

We next verify that these block bijections describe the nonadjacency
relation between distinct neighbour classes. Let
$x = [u_i+h]\in C_i$ and $y = [u_j+h']\in C_j$. Since
$h,h'\in J^{2e}$ and $J^2 = 0$, we have $\beta(h,h') = 0$.
Consequently,
\begin{equation}\label{eq:between-class-form}
\beta(u_i+h,u_j+h')
= 
\beta(u_i,u_j)+\beta(u_i,h')+\beta(h,u_j).
\end{equation}

Suppose first that $A_{ij} = 1$. Then $\beta(u_i,u_j)\in J$. The
other two terms on the right-hand side of
\eqref{eq:between-class-form} also belong to $J$. Hence
$\beta(u_i+h,u_j+h')\in J$. Geometrically, this reflects the fact
that the neighbour classes $C_i$ and $C_j$ are orthogonal in the
quotient geometry $\operatorname{PG}(2e-1,q)$, so the symplectic
product of any two of their lifts lies in $J$. It follows that $x$ and $y$ are nonadjacent in $Y(2e,K)$ if and only if
$\beta(u_i+h,u_j+h') = 0$. By \eqref{eq:between-class-form}, this is
equivalent to
\begin{equation}\label{eq:non-neighb-cond}
\beta(u_i,h')
= 
-\beta(u_i,u_j)-\beta(h,u_j).
\end{equation}

If $x\in B_{i,j}(c)$, then $\beta(h,u_j) = c$.
Equation~\eqref{eq:non-neighb-cond} shows that the non-neighbours of
$x$ in $C_j$ are precisely the vertices in
$D_{j,i}(-a_{ij}-c) = \sigma_{i,j}\bigl(B_{i,j}(c)\bigr)$.
Therefore, when $A_{ij} = 1$, we have
$x\not\sim y$ if and only if
$y\in \sigma_{i,j}\bigl(B_i^{e(i,j)}(x)\bigr)$.

The block correspondence is symmetric. Indeed, $D_{j,i}(d) = B_{j,i}(-d)$ when $d\in J$. Similarly, $D_{i,j}(d) = B_{i,j}(-d)$. It follows
from \eqref{eq:sigma-definition} that
$$\sigma_{i,j}\bigl(B_{i,j}(c)\bigr) = D_{j,i}(-a_{ij}-c)
= B_{j,i}(a_{ij}+c).$$
Since $a_{ji} = \beta(u_j,u_i) = -a_{ij}$, we obtain
$$\sigma_{j,i}\bigl(B_{j,i}(a_{ij} + c)\bigr)
= D_{i,j}\bigl(-a_{ji} - a_{ij} - c\bigr) = D_{i,j}(-c) = B_{i,j}(c).
$$
Hence $\sigma_{j,i} = \sigma_{i,j}^{-1}$.

Now suppose that $i\neq  j$ and $A_{ij} = 0$. Then
$\beta_0(\overline{u}_i,\overline{u}_j)\neq  0$, and hence
$\beta(u_i,u_j)\notin J$. Geometrically, the neighbour classes $C_i$ and $C_j$ are not orthogonal in the quotient geometry.

On the other hand, $\beta(u_i,h')\in J$, $\beta(h,u_j)\in J$, and
$\beta(h,h') = 0$. It follows from \eqref{eq:between-class-form} that
$\beta(u_i+h,u_j+h')\notin J$. Consequently, no vertex of $C_i$ is
adjacent in $Y(2e,K)$ to a vertex of $C_j$.

Combining the diagonal case with the two cases for distinct neighbour
classes, we obtain the following adjacency rule for all distinct
vertices $x\in C_i$ and $y\in C_j$. If $e(i,j) = 0$, then
$x\not\sim y$. If $e(i,j)\neq  0$, then we have $x\sim y$ if and only if
$y\notin\sigma_{i,j}\bigl(B_i^{e(i,j)}(x)\bigr)$.
This is precisely the adjacency rule in Construction~\ref{Con1}.

\begin{theorem}
The graph $Y(2e,K)$ is isomorphic to a graph obtained from
Construction~\ref{Con1}. The affine design on each neighbour class is
the point--hyperplane affine design of $\operatorname{AG}(2e-1,q)$, with
affine parameter $r = q^{2e-3}$, and the symmetric design on the set
of neighbour classes is the point--hyperplane design of
$\operatorname{PG}(2e-1,q)$ under the symplectic polarity induced by
$\beta_0$.
\end{theorem}

\begin{proof}
For every $i$, the bijection
$\varphi_{H_i,u_i}\colon H_i\to C_i$ given by $h\mapsto[u_i+h]$ identifies $C_i$ with the point set of its affine design. The matrix
$L = (e(i,j))$ and the block bijections $\sigma_{i,j}$ constructed
above satisfy all the requirements of Construction~\ref{Con1},
including the symmetry condition $\sigma_{j,i} = \sigma_{i,j}^{-1}$ verified just prior. Moreover, the preceding case analysis shows that,
under these bijections, adjacency in $Y(2e,K)$ agrees exactly with
the adjacency rule of Construction~\ref{Con1}. Hence $Y(2e,K)$ is
isomorphic to the graph obtained from that construction.
\end{proof}

\section{A conditional recognition theorem}
\label{sec:condrec}

The preceding construction raises the question of whether the
Hjelmslev-geometric data underlying a symplectic graph can be
recovered from the graph structure alone. In full generality, the
answer is negative. The symmetric design defining the matrix $A$ may be arbitrary and, subject only to the conditions
$\sigma_{j,i} = \sigma_{i,j}^{-1}$ and $\sigma_{i,i} = \operatorname{id}$,
the block bijections may be chosen independently. Thus, arbitrary data in Construction~\ref{Con1} need not arise from a single symplectic form over a finite ring.

However, when the data satisfy natural compatibility conditions
reflecting the Hjelmslev structure, the graph can be recognized as a symplectic graph. We now make this precise.

Let $K = \mathbb{F}_q[\varepsilon]/(\varepsilon^2)$ with $q = p^f$,
or $K = \operatorname{GR}(p^2,f)$, and let $J$ denote the maximal
ideal of $K$. In either case, $K/J \cong \mathbb{F}_q$, $J^2 = 0$,
and $|J| = q$. We regard $J$ as a vector space over
$K/J \cong \mathbb{F}_q$ by defining $\overline{a}\,z = az$ for
$\overline{a} \in K/J$ and $z \in J$, where $a \in K$ is any lift
of $\overline{a}$. This action is well defined: if $a'$ is another
lift, then $a - a' \in J$, and hence $(a - a')z \in J^2 = 0$. With
this vector-space structure, $J$ is one-dimensional over
$\mathbb{F}_q$. Fix an $\mathbb{F}_q$-linear isomorphism
$\tau\colon \mathbb{F}_q \to J$, and extend $\tau$ coordinatewise to
$\mathbb{F}_q^{2e}$, so that
$\tau(h_1,\ldots,h_{2e})
 = (\tau(h_1),\ldots,\tau(h_{2e}))$ for $(h_1,\ldots,h_{2e}) \in \mathbb{F}_q^{2e}$.

Let $W = \mathbb{F}_q^{2e}$, and let
$\beta_0\colon W \times W \to \mathbb{F}_q$ be a nondegenerate
alternating bilinear form. Choose a symplectic basis of $W$ so that
the matrix of $\beta_0$ is
$$M =
\begin{pmatrix}
O_e & I_e \\
-I_e & O_e
\end{pmatrix}.
$$
Let $\beta\colon K^{2e} \times K^{2e} \to K$ be the alternating
bilinear form defined by the same matrix $M$. Then $\beta$ is
nondegenerate and alternating, and its reduction modulo $J$ is $\beta_0$.

Choose one normalized representative $u_i \in W$ for each point of
$\operatorname{PG}(2e-1,q)$, where normalization means that the last
nonzero coordinate of $u_i$ is equal to $1$. Let $s_i$ denote the
position of this coordinate, and define
$H_i = \{h \in W : h_{s_i} = 0\}$. Then $H_i$ is a
$(2e-1)$-dimensional vector space over $\mathbb{F}_q$ and naturally
carries the point--hyperplane affine design of $\operatorname{AG}(2e-1,q)$.

Let $\Gamma$ be a graph obtained from Construction~\ref{Con1}, with
neighbour classes $\mathcal{C} = \{C_1,\ldots,C_m\}$. Assume that
the following conditions hold.

\begin{enumerate}[label = \textup{(\roman*)}]

\item The classes $C_i$ are indexed by the points $\langle u_i
\rangle$ of $\operatorname{PG}(2e-1,q)$, and for every $i$ there is an
affine-design isomorphism $\theta_i\colon H_i \to C_i$. Geometrically,
this identifies each neighbour class with the affine space structure
of the corresponding Hjelmslev neighbour class.

\item The symmetric incidence matrix $A = (A_{ij})$ used in
Construction~\ref{Con1} is induced by the symplectic polarity:
$A_{ij} = 1$ if and only if $\beta_0(u_i,u_j) = 0$. Geometrically,
this means that $A$ records the orthogonality relation in the
quotient projective geometry $\operatorname{PG}(2e-1,q)$.

\item For every pair $i,j$ with $A_{ij} = 1$, define
$p_{i,j}\colon H_i \to \mathbb{F}_q$ by
$p_{i,j}(h) = \beta_0(h,u_j)$. Under the identification $\theta_i$,
the parallel class $\mathcal{B}_i^{e(i,j)}$ consists of the fibres
of $p_{i,j}$. More precisely, for every $c \in \mathbb{F}_q$, put
$B_{i,j}(c) = \{\theta_i(h) : p_{i,j}(h) = c\}$; then
$\mathcal{B}_i^{e(i,j)} = \{B_{i,j}(c) : c \in \mathbb{F}_q\}$.
Geometrically, the parallel classes are determined by the symplectic
pairing with the residue representatives.

\item For every $i$, choose a lift $\widetilde{u}_i \in K^{2e}$ of
$u_i$ such that the $s_i$th coordinate of $\widetilde{u}_i$ is
equal to $1$. For every pair $i,j$ with $A_{ij} = 1$, define
$\gamma_{ij} \in \mathbb{F}_q$ by
$\beta(\widetilde{u}_i,\widetilde{u}_j) = \tau(\gamma_{ij})$. The
block bijections satisfy
$\sigma_{i,j}(B_{i,j}(c)) = B_{j,i}(c + \gamma_{ij})$ for every
$c \in \mathbb{F}_q$. The constants $\gamma_{ij}$ measure the
failure of the chosen lifts to be orthogonal in the Hjelmslev
geometry, even when their reductions are orthogonal in the quotient.

\end{enumerate}

We first observe that the functionals $p_{i,j}$ appearing
in~\textup{(iii)} are nonzero. For each $i$, define
$\ell_i\colon W \to \mathbb{F}_q$ by $\ell_i(h) = h_{s_i}$, so
that $H_i = \ker(\ell_i)$. Consider the linear map
$\delta\colon W \to W^*$ defined by
$\delta(v)(h) = \beta_0(h,v)$. Since $\beta_0$ is nondegenerate,
$\delta$ is an isomorphism, and therefore there is a unique nonzero
vector $v_i \in W$ such that $\beta_0(h,v_i) = \ell_i(h)$ for every
$h \in W$. Using the convention
$H_i^{\perp_{\beta_0}}
 = \{v \in W : \beta_0(h,v) = 0
   \text{ for every } h \in H_i\}$,
we obtain $H_i^{\perp_{\beta_0}} = \langle v_i \rangle$. Moreover,
since the $s_i$th coordinate of $u_i$ is $1$, we have
$\beta_0(u_i,v_i) = \ell_i(u_i) = 1$.

Suppose that $A_{ij} = 1$ and $p_{i,j} = 0$. Then
$\beta_0(h,u_j) = 0$ for every $h \in H_i$, so
$u_j \in H_i^{\perp_{\beta_0}} = \langle v_i \rangle$. Thus
$u_j = \alpha v_i$ for some $\alpha \in \mathbb{F}_q^\times$, and
hence
$\beta_0(u_i,u_j) = \alpha\beta_0(u_i,v_i) = \alpha \neq  0$,
contrary to $A_{ij} = 1$. Therefore $p_{i,j} \neq  0$.

Condition~\textup{(iv)} is the global compatibility condition for
the Hjelmslev structure. The constants $\gamma_{ij}$ measure the
possible failure of the chosen lifts $\widetilde{u}_i$ and
$\widetilde{u}_j$ to be orthogonal in $K^{2e}$, even when their
reductions are orthogonal in $W$. Since $\beta$ is alternating,
$\gamma_{ji} = -\gamma_{ij}$ and $\gamma_{ii} = 0$. Consequently,
the translation $c \mapsto c + \gamma_{ij}$ has inverse
$c \mapsto c + \gamma_{ji}$, so the formulas in~\textup{(iv)} are
compatible with the requirement
$\sigma_{j,i} = \sigma_{i,j}^{-1}$.

\begin{theorem}[Conditional recognition theorem]
\label{thm:condrec}
Suppose that a graph $\Gamma$ obtained from
Construction~\ref{Con1} satisfies conditions \textup{(i)--(iv)}
above. Then $\Gamma \cong Y(2e,K)$, where
$K = \mathbb{F}_q[\varepsilon]/(\varepsilon^2)$ or
$K = \operatorname{GR}(p^2,f)$, with $q = p^f$ and $p$ prime.
\end{theorem}

\begin{proof}
For each $i$, define
$\widetilde{C}_i
 = \{[\widetilde{u}_i + \tau(h)] : h \in H_i\}
 \subseteq V(Y(2e,K))$.
Since the $s_i$th coordinate of $\widetilde{u}_i$ is $1$ and
$h_{s_i} = 0$ for every $h \in H_i$, the vector
$\widetilde{u}_i + \tau(h)$ has a unit $s_i$th coordinate and
therefore represents a vertex of $Y(2e,K)$.

The map $H_i \to \widetilde{C}_i$ given by
$h \mapsto [\widetilde{u}_i + \tau(h)]$ is injective. Indeed, if
$[\widetilde{u}_i + \tau(h)]
 = [\widetilde{u}_i + \tau(h')]$ for some $h,h' \in H_i$, then
$\widetilde{u}_i + \tau(h)
 = \lambda(\widetilde{u}_i + \tau(h'))$ for some $\lambda \in K^\times$. Comparing the $s_i$th coordinates
gives $\lambda = 1$, and hence $\tau(h) = \tau(h')$. Since $\tau$ is injective, $h = h'$. The map is therefore a bijection onto
$\widetilde{C}_i$.

In fact, $\widetilde{C}_i$ consists precisely of the vertices whose
reductions correspond to the projective point $\langle u_i \rangle$.
To see this, let $[v]$ be such a vertex. After multiplying $v$ by a
unit, we may assume that its $s_i$th coordinate is $1$. Then
$v - \widetilde{u}_i \in J^{2e}$ and its $s_i$th coordinate is
zero. Since $\tau$ is a bijection from $\mathbb{F}_q$ to $J$, there
is a unique $h \in H_i$ such that
$v - \widetilde{u}_i = \tau(h)$, and hence
$[v] = [\widetilde{u}_i + \tau(h)] \in \widetilde{C}_i$. It
follows that the sets $\widetilde{C}_i$ are mutually disjoint and
partition the vertex set of $Y(2e,K)$, forming exactly the neighbour
classes of the projective Hjelmslev geometry $\operatorname{PHG}(2e-1,K)$.

For each $i$, define $\Phi_i\colon C_i \to \widetilde{C}_i$ by
$\Phi_i(\theta_i(h)) = [\widetilde{u}_i + \tau(h)]$. The maps
$\Phi_i$ combine to give a bijection
$\Phi\colon V(\Gamma) \to V(Y(2e,K))$.

We verify that $\Phi$ preserves adjacency. Let
$x = \theta_i(h) \in C_i$ and $y = \theta_j(h') \in C_j$, where
$h \in H_i$ and $h' \in H_j$. Since
$\tau(h), \tau(h') \in J^{2e}$ and $J^2 = 0$, we have
$\beta(\tau(h),\tau(h')) = 0$, and consequently
\begin{equation}\label{eq:condrec-expansion}
\beta\bigl(\widetilde{u}_i + \tau(h),\,
           \widetilde{u}_j + \tau(h')\bigr)
= \beta(\widetilde{u}_i,\widetilde{u}_j)
+ \beta(\widetilde{u}_i,\tau(h'))
+ \beta(\tau(h),\widetilde{u}_j).
\end{equation}

Suppose first that $A_{ij} = 0$. By condition~\textup{(ii)},
$\beta_0(u_i,u_j) \neq  0$, so the reduction modulo $J$ of the
left-hand side of~\eqref{eq:condrec-expansion} is nonzero. Hence
$\beta(\widetilde{u}_i + \tau(h),\,
       \widetilde{u}_j + \tau(h')) \notin J$,
and $\Phi(x)$ and $\Phi(y)$ are not adjacent in $Y(2e,K)$. Since
Construction~\ref{Con1} places no edges between $C_i$ and $C_j$ when $A_{ij} = 0$, adjacency is preserved in this case.

Now suppose that $A_{ij} = 1$. Then $\beta_0(u_i,u_j) = 0$, so
$\beta(\widetilde{u}_i,\widetilde{u}_j) \in J$. By
condition~\textup{(iv)},
$\beta(\widetilde{u}_i,\widetilde{u}_j) = \tau(\gamma_{ij})$.
By~\eqref{eq:beta-coeff}, since $\tau$ is $\mathbb{F}_q$-linear
and $\widetilde{u}_j$ reduces to $u_j$, it follows that
$\beta(\tau(h),\widetilde{u}_j)
 = \tau(\beta_0(h,u_j))
 = \tau(p_{i,j}(h))$.
Similarly,
$\beta(\widetilde{u}_i,\tau(h'))
 = \tau(\beta_0(u_i,h'))
 = -\tau(\beta_0(h',u_i))
 = -\tau(p_{j,i}(h'))$.
Substituting these identities
into~\eqref{eq:condrec-expansion} gives
$$\beta\bigl(\widetilde{u}_i + \tau(h),\,
           \widetilde{u}_j + \tau(h')\bigr)
= \tau\bigl(\gamma_{ij} + p_{i,j}(h) - p_{j,i}(h')\bigr).
$$ Since $\tau$ is injective,
$\beta(\widetilde{u}_i + \tau(h),\,
       \widetilde{u}_j + \tau(h')) = 0$ if and only if
$p_{j,i}(h') = p_{i,j}(h) + \gamma_{ij}$.

Put $c = p_{i,j}(h)$. Then $x \in B_{i,j}(c)$, and
condition~\textup{(iv)} gives
$\sigma_{i,j}(B_{i,j}(c)) = B_{j,i}(c + \gamma_{ij})$. Since
$B_i^{e(i,j)}(x) = B_{i,j}(c)$, we obtain
$\sigma_{i,j}(B_i^{e(i,j)}(x))
 = B_{j,i}(p_{i,j}(h) + \gamma_{ij})$.
Consequently,
$$y \in \sigma_{i,j}\bigl(B_i^{e(i,j)}(x)\bigr)
\, \iff\,
p_{j,i}(h') = p_{i,j}(h) + \gamma_{ij}$$ $$\iff\,
\beta\bigl(\widetilde{u}_i + \tau(h),\,
           \widetilde{u}_j + \tau(h')\bigr) = 0.
$$ 
By Construction~\ref{Con1}, distinct vertices $x$ and $y$ are
adjacent in $\Gamma$ precisely when
$y \notin \sigma_{i,j}(B_i^{e(i,j)}(x))$. On the other hand, when
$A_{ij} = 1$, the symplectic product of $\Phi(x)$ and $\Phi(y)$ belongs to $J$, and these vertices are adjacent in $Y(2e,K)$ precisely when that product is nonzero. Therefore
$x \sim_\Gamma y$ if and only if
$\Phi(x) \sim_{Y(2e,K)} \Phi(y)$.

The case $i = j$ is included in the preceding argument. Indeed,
$A_{ii} = 1$, $\gamma_{ii} = 0$, and
$\sigma_{i,i} = \operatorname{id}$. For distinct $h,h' \in H_i$,
we obtain
$\beta(\widetilde{u}_i + \tau(h),\,
       \widetilde{u}_i + \tau(h'))
 = \tau(p_{i,i}(h) - p_{i,i}(h'))$,
and hence
$\beta(\widetilde{u}_i + \tau(h),\,
       \widetilde{u}_i + \tau(h')) = 0$ if and only if $p_{i,i}(h) = p_{i,i}(h')$, which is exactly the
diagonal nonadjacency rule in Construction~\ref{Con1}.

Thus $\Phi$ is a graph isomorphism, and therefore
$\Gamma \cong Y(2e,K)$.
\end{proof}

In the equal-characteristic case
$K = \mathbb{F}_q[\varepsilon]/(\varepsilon^2)$, we may identify
$\mathbb{F}_q$ with the coefficient field of $K$ and choose
$\widetilde{u}_i = u_i$. Then, whenever $A_{ij} = 1$, we have
$\beta(\widetilde{u}_i,\widetilde{u}_j)
 = \beta_0(u_i,u_j) = 0$,
so $\gamma_{ij} = 0$ for every pair with $A_{ij} = 1$, and
condition~\textup{(iv)} reduces to
$\sigma_{i,j}(B_{i,j}(c)) = B_{j,i}(c)$. Geometrically, this means
that the block bijections are purely determined by the quotient
geometry, with no infinitesimal correction.

In the mixed-characteristic case $K = \operatorname{GR}(p^2,f)$,
there is no unital embedding of $\mathbb{F}_q$ into $K$, since the
two rings have different characteristics. Although $K$ has a
Teichm\"uller system of representatives for its residue field, this
system is not generally closed under addition. Consequently,
orthogonal vectors over the residue field need not have orthogonal
chosen lifts in $K^{2e}$. The constants $\gamma_{ij}$ may therefore
be nonzero, and the block bijections may involve translations of the
fibre labels:
$\sigma_{i,j}(B_{i,j}(c)) = B_{j,i}(c + \gamma_{ij})$.
Geometrically, the Teichm\"uller carry introduces an infinitesimal
correction to the block bijections that reflects the mixed-characteristic
arithmetic of the Galois ring.

Thus Construction~\ref{Con1} is more general than the symplectic
graph construction over either of the two possible coefficient
rings. Theorem~\ref{thm:condrec} gives a conditional recognition
result: if the affine designs and block bijections satisfy the
stated symplectic compatibility conditions, then the resulting
graph is isomorphic to $Y(2e,K)$.

\section{Two examples}
\label{sec:examples}

We illustrate the preceding identification in the smallest nontrivial
case, namely $q = 2$ and $e = 2$. Let $K_1 = \mathbb{F}_2[\varepsilon]/(\varepsilon^2)$ and $K_2 = \mathbb{Z}/4\mathbb{Z}$, with respective maximal ideals
$J_1 = \{0,\varepsilon\}$ and $J_2 = \{0,2\}$.
In both cases, $|J| = 2$, $K/J\cong\mathbb{F}_2$, $J^2 = 0$,
and the vertex set of $Y(4,K)$ is the point set of the projective
Hjelmslev geometry $\operatorname{PHG}(3,K)$. By
Theorem~\ref{thm:BG-param}, the graphs $Y(4,K)$ have divisible
design graph parameters $(120,28,12,6,15,8)$.

The fifteen neighbour classes of $\operatorname{PHG}(3,K)$ are indexed
by the points of the quotient geometry $\operatorname{PG}(3,2)$. 
We identify these points with the nonzero vectors
$\overline{u}_i\in\mathbb{F}_2^4$ for $1\le i\le 15$, where
$\overline{u}_i$ 
is the four-bit binary expansion of $i$ with the least
significant bit written first. 

For either ring, let $u_i\in K^4$ be
the lift of $\overline{u}_i$ using the representatives $0$ and $1$.
Let $s_i$ be the position of the last nonzero coordinate of
$\overline{u}_i$, and put $H_i = \{h\in J^4:h_{s_i} = 0\}$.
Let $\rho$ denote the nonzero element of $J$. If
$\{r_1,r_2,r_3\} = [4]\setminus\{s_i\}$ with $r_1>r_2>r_3$, then the map
$$\theta_i(a_1,a_2,a_3) = \bigl[u_i+\sum_{t = 1}^3 a_t\rho \mathbf{e}_{r_t}\bigr]$$
identifies the neighbour class $C_i$ with $\operatorname{AG}(3,2)$.
Thus each neighbour class carries the point--hyperplane affine design
with parameters $(2,2)$. Its seven parallel classes correspond to the
seven nonzero linear functionals on $\mathbb{F}_2^3$.

Let $\beta_0$ be the reduction of $\beta$ modulo $J$. Define
$A_{ij} = 1$ if and only if
$\beta_0(\overline{u}_i,\overline{u}_j) = 0$.
Then $A$ is the incidence matrix of the symplectic point--hyperplane
design $2\text{-}(15,7,3)$. Geometrically, $A$ records the
orthogonality relation in the quotient projective geometry
$\operatorname{PG}(3,2)$. For $A_{ij} = 1$, consider the functional
$\psi_{i,j}\colon H_i\to J$ given by $\psi_{i,j}(h) = \beta(h,u_j)$.
Under the identification $\theta_i$, this functional is one of the
seven nonzero linear functionals on $\mathbb{F}_2^3$. Let
$L_{ij}\in\{1,\ldots,7\}$ be the corresponding parallel-class label,
and put $L_{ij} = 0$ if $A_{ij} = 0$. Since $\psi_{i,j}$ depends only on
$\beta_0$, the matrices $A$ and $L$ are the same for $K_1$ and $K_2$.

For $A_{ij} = 1$, the block bijection $\sigma_{i,j}$ is determined on
the two blocks by $c\mapsto -\beta(u_i,u_j)-c$ for $c\in J$.
Since $|J| = 2$, this bijection preserves the two block labels if
$\beta(u_i,u_j) = 0$, and interchanges them if
$\beta(u_i,u_j) = \rho$. 

Let $S = (S_{ij})$ record this by setting
$S_{ij}\in \{0, 1, 2\}$ according to $A_{ij} = 0$, $\beta(u_i,u_j) = 0$, or $\beta(u_i,u_j) = \rho$, respectively.
The matrix $S$ encodes the infinitesimal (nilpotent) part of the
Hjelmslev structure: the entries equal to $2$ correspond to pairs of
orthogonal neighbour classes for which the Teichm\"uller carry
introduces a nontrivial correction to the block bijection.

For $K_1 = \mathbb{F}_2[\varepsilon]/(\varepsilon^2)$, the lifts $u_i$ lie in the coefficient field $\mathbb{F}_2$. Hence $A_{ij} = 1$ implies
$\beta(u_i,u_j) = 0$, so every active block bijection is
label-preserving. Thus $S_{ij} = A_{ij}$ for all $i,j$. Geometrically,
this means that the block bijections are purely determined by the
quotient geometry, with no infinitesimal correction. In particular,
the independent transversal $\mathcal{T}_0 = \{[u_i] : \langle u_i\rangle\in\operatorname{PG}(3,2)\}$ exists, corresponding to the natural section of the Hjelmslev
geometry arising from the coefficient field embedding.

For $K_2 = \mathbb{Z}/4\mathbb{Z}$, the same $0/1$ lifts give values
$\beta(u_i,u_j)\in\{0,2\}$. 
With the ordering and local block labels chosen above, the matrix $S$ is
{\footnotesize
$$\renewcommand{\arraystretch}{1.05}
\left[
\begin{array}{rrrrrrrrrrrrrrr}
1&1&1&0&0&0&0&1&1&1&1&0&0&0&0\\
1&1&1&1&1&1&1&0&0&0&0&0&0&0&0\\
1&1&1&0&0&0&0&0&0&0&0&2&2&2&2\\
0&1&0&1&0&1&0&1&0&1&0&1&0&1&0\\
0&1&0&0&1&0&1&1&0&1&0&0&1&0&1\\
0&1&0&1&0&1&0&0&1&0&1&0&1&0&1\\
0&1&0&0&1&0&1&0&1&0&1&2&0&2&0\\
1&0&0&1&1&0&0&1&1&0&0&1&1&0&0\\
1&0&0&0&0&1&1&1&1&0&0&0&0&1&1\\
1&0&0&1&1&0&0&0&0&1&1&0&0&1&1\\
1&0&0&0&0&1&1&0&0&1&1&2&2&0&0\\
0&0&2&1&0&0&2&1&0&0&2&1&0&0&2\\
0&0&2&0&1&1&0&1&0&0&2&0&1&1&0\\
0&0&2&1&0&0&2&0&1&1&0&0&1&1&0\\
0&0&2&0&1&1&0&0&1&1&0&2&0&0&1
\end{array}
\right].
$$}
The differences with the previous case are precisely in the eighteen positions where the entry is $2$ instead of $1$.

Thus the two examples
have the same matrices $A$ and $L$, but different block-bijection
matrices $S$. Together with the common affine design on each neighbour
class, the data $A$, $L$, and $S$ determine the corresponding graphs completely.

A direct computation using GAP~\cite{GAP} and the GRAPE
package~\cite{GRAPE} confirms that the two graphs are not isomorphic.
Nevertheless, 
$$\operatorname{Aut}(Y(4,K_1)) \cong \operatorname{Aut}(Y(4,K_2)) \cong \bigl((C_2)^9:A_6\bigr):(C_2\times C_2).$$
Thus the parameter set and the
abstract isomorphism type of the full automorphism group do not
distinguish the two graphs. The difference is encoded by the
block-bijection matrix $S$, which reflects the arithmetic of the
underlying ring as manifested in its Hjelmslev geometry.

\section*{Acknowledgements}  

Sergey Goryainov and Vladislav Kabanov were supported by the grant of the Natural Science Foundation of Hebei Province (Project No.~A2023205045) and by the 111 Center (Grant No.~D26018). Computations were performed using GAP~\cite{GAP} and the GRAPE package~\cite{GRAPE}.

\end{document}